\documentclass[11pt,a4paper]{amsart}
\usepackage{amsmath,amsfonts,amsthm,amsopn,color,amssymb,enumitem}
\usepackage[a4paper]{geometry}
\usepackage{palatino}
\usepackage{graphicx}
\usepackage[colorlinks=true,linkcolor=blue,citecolor=blue,urlcolor=black]{hyperref}
\usepackage{cite}

\usepackage{relsize}
\usepackage{esint}
\usepackage{verbatim}
\usepackage{mathrsfs}
\usepackage{xcolor}
\usepackage{tikz}
\IfFileExists{ulem.sty}{\usepackage[normalem]{ulem}}{}

\numberwithin{equation}{section}

\newcommand{\e}{\varepsilon}

\newcommand{\R}{\mathbb{R}}

\renewcommand{\leq}{\leqslant}
\renewcommand{\geq}{\geqslant}
\renewcommand{\a }{\alpha }

\newcommand{\U}{{\mathcal{U}}}

\newcommand{\W}{\mathcal W}

\newcommand{\beq}{\begin{equation}}
\newcommand{\eeq}{\end{equation}}

\newcommand{\DK}{\mathcal D_{\mathcal K}}

\newtheorem{theorem}{Theorem}[section]
\newtheorem*{theorem*}{Theorem}
\newtheorem{lemma}[theorem]{Lemma}

\newtheorem{proposition}[theorem]{Proposition}

\theoremstyle{definition}
\newtheorem{remark}[theorem]{Remark}

\begin{document}

\title[Bubble towers for a critical local-nonlocal equation]{Bubble towers for a critical equation with competing local and nonlocal terms}

\author[M. Musso]{Monica Musso}
\address{\noindent  Department of Mathematical Sciences, University of Bath, UK}
\email{mm2683@bath.ac.uk}

\author[G. M. Rago]{Giuseppe Mario Rago}
\address{\noindent  Dipartimento di Matematica, Universit\`a degli Studi di Bari Aldo Moro, Italy }
\email{g.rago6@phd.uniba.it}

\subjclass[2020]{35J61, 35B33, 35B44, 35J20}
\keywords{Critical exponent; Hartree nonlinearity; Hardy-Littlewood-Sobolev inequality; bubble towers; Kelvin transform; Lyapunov-Schmidt reduction}

\begin{abstract}
We prove the existence of positive bubble towers of arbitrary length for the conformally invariant equation
\[
\Delta u+u^{\frac{n+2}{n-2}}-\e\left(\int_{\R^n}\frac{u(y)^{\frac{n+\a}{n-2}}}{|x-y|^{n-\a}}\,dy\right)u^{\frac{\a+2}{n-2}}=0\qquad\text{in }\R^n ,
\]
for every $n\geq3$, $2<\a<n$ and sufficiently small $\e>0$. The towers arise from the competition between two critical nonlinearities of opposite signs, which alone determines the separation of the scales. All consecutive scale ratios satisfy the same asymptotic law, independently of the number of bubbles. In particular, the number of positive solutions up to dilations tends to infinity as $\e\to0^+$.
A key feature of our result is that it covers the entire range $2<\a<n$, including the non-Lipschitz regime. This is achieved by combining energy and relative pointwise estimates in a Lyapunov--Schmidt reduction, yielding a uniform asymptotic description of the towers throughout $\R^n$.
\end{abstract}

\maketitle

\section{Introduction and main results}
\noindent We consider the equation
\begin{equation}\label{pb}
\Delta u+u^{\frac{n+2}{n-2}}
-\e \left(\int_{\R^n}\frac{u(y)^{\frac{n+\alpha}{n-2}}}{|x-y|^{n-\alpha}}\,dy\right)
 u^{\frac{\alpha+2}{n-2}}=0
\qquad\text{in }\R^n,
\end{equation}
where
$$n\ge 3,\qquad 2<\alpha<n,\qquad \e>0.$$
The two nonlinearities in \eqref{pb} are critical and have opposite signs: the local one is the Sobolev-critical power, while the nonlocal one, of Hartree type, is critical in the sense of the Hardy--Littlewood--Sobolev inequality  (see \cite{L}). Both terms are invariant under the whole conformal group of $\R^n$, in particular under translations, dilations and the Kelvin transform. So the problem has no intrinsic length scale, and there is no potential, no boundary and no perturbation of the exponents which could select the position or the scale of a bubble. \ \\
We point out that, without the nonlocal term, all the positive solutions are the bubbles, up to translations, by the classification established in \cite{CGS} by Caffarelli, Gidas and Spruck. \ \\
Our main result is that the competition between the two critical terms changes this picture: for every integer $\ell\ge2$ and for $\e$ small, problem \eqref{pb} has a positive radial solution which is a tower of $\ell$ bubbles centred at the origin. Moreover, the same competition determines the separation of the scales, since all the ratios between consecutive scales are asymptotic to $\left(\frac{B_{n,\a}}{A_n}\,\e\right)^{\frac{2}{\a-2}}$, where $A_n$ and $B_{n,\a}$ are explicit positive constants (see Theorem \ref{thm:main}). In particular, the number of positive solutions of \eqref{pb}, up to dilations, tends to infinity as $\e\to0$, because the Dirichlet energy $\int_{\R^n}|\nabla u_\e|^2$ of a tower of $\ell$ bubbles tends to $\ell$ times the energy of a single bubble. The result holds for every $\a\in(2,n)$ and the condition $\a>2$ is natural for this phenomenon. \ \\ \\
The mechanism is the following. Since a dilation of a solution is again a solution, the equation can prescribe only the ratios between the scales. Two bubbles whose scales have ratio $\rho\ll1$ interact in two ways, with opposite signs: through the local term, with an interaction of order $\rho^{\frac{n-2}{2}}$, and through the nonlocal term, with a repulsive interaction of order $\e\rho^{\frac{n-\a}{2}}$. Since $\a>2$, the nonlocal interaction decays more slowly in $\rho$ and the two balance exactly when $\rho\asymp\e^{\frac{2}{\a-2}}$. This is the mechanism that selects the scales. For two bubbles, the solution is close to $\mathcal U_\mu+\mathcal U_{\mu^{-1}}$, where $\mathcal U_\lambda$ is the bubble of scale $\lambda$ and $\mu \asymp \e^{\frac1{\a-2}}$. One bubble concentrates at the origin and the other one spreads, and the two are exchanged by the Kelvin transform. \ \\
We stress that our construction covers the whole range $2<\a<n$. \\
We want to put in evidence that the constructions of solutions by a Lyapunov--Schmidt reduction that we know for critical Hartree-type equations restrict the order of the Riesz potential so that the nonlocal nonlinearity is Lipschitz, which in our notation means $q\ge2$, that is $\a\ge n-4$ (see Subsection \ref{sub:features} below). \ \\
Moreover, when $n\ge7$ and $2<\a<n-4$ we have $1<q<2$ and the map $t\mapsto t^{q-1}$ is not Lipschitz at $t=0$, so that the usual contraction argument in a ball of the energy space is not available. What makes this range accessible here is the choice of the set in which the remainder term is found, defined by a pointwise bound relative to the approximate solution and by an energy bound: the first one keeps the solution pointwise comparable with the approximate solution, so that the lack of regularity of $t\mapsto t^{q-1}$ at $t=0$ never enters, while the second one allows us to recover the first one, also where two consecutive bubbles have the same height. In this way the contraction can be carried out in the Dirichlet norm alone. This mechanism is described in Subsection \ref{sub:strategy} and in Remark \ref{rem:roles}. \ \\ \\
We now describe some results which are related to ours. More specifically, the positive solutions of the critical Hartree equation are classified in \cite{DY} for $n-\a\le4$ and they are also nondegenerate as stated by \cite{LLTX}. When two Hartree terms, both critical and attractive, are combined, the explicit form of the positive solutions is obtained in \cite{YZZ}. Here, instead, the two critical terms have opposite signs. \ \\
A competition in a conformally invariant setting has been considered very recently by Ceresa Dussel, Medina and Pistoia in \cite{CMP}, for a critical system in $\R^n$, $n\ge5$, with a weak repulsive coupling. In their solutions one component is close to a bubble, while the other one is a sum of bubbles with the same scale, centred at the vertices of a regular polygon, and this scale is selected by the balance between the interaction of the bubbles and the coupling. In our case there is only one equation, all the bubbles are concentric and the balance selects all the ratios between their scales. \ \\
A similar picture appears in the Nirenberg problem. Indeed, Li, Nguyen and Wang in \cite{LNW} recently constructed axisymmetric two-bump solutions and after stereographic projection one bump concentrates while the other one spreads (see \cite[Appendix A]{LNW} for all the details). There the ratio between the two scales is determined by the prescribed curvature, while here it is determined by the competition between the two critical terms. \ \\
Bubble towers have been also constructed for slightly supercritical problems in bounded domains \cite{DDM,GJP} and, in the whole space, for supercritical problems with a subcritical perturbation in \cite{CDG}; see also \cite{ADQ} for a fractional equation with mixed growth, where the number of positive radial solutions becomes arbitrarily large. In those works the tower is produced by a perturbation of the critical exponent, while here both exponents are critical and the tower is produced by the nonlocal term alone. For the biharmonic Hartree problem in a punctured domain, Tan and Yang constructed towers of alternating-sign bubbles concentrating at the centre of the hole \cite{TY}.

\subsection*{Notations and main result}
It is convenient to set
\begin{equation*}
p:=\frac{n+2}{n-2},\qquad
q:=\frac{n+\alpha}{n-2},\qquad
q-1=\frac{\alpha+2}{n-2},\qquad r_\a:=\frac{n-\a}{n-2}
\end{equation*}
and to introduce
\begin{equation}\label{nonlocalterm}
\mathcal N(u)(x):=\big(I_\a*u^q\big)(x)\,u^{q-1}(x),\qquad I_\alpha*g(x):=\int_{\mathbb R^n}\frac{g(y)}{|x-y|^{n-\alpha}}\,dy.
\end{equation}
Thus \eqref{pb} becomes
\begin{equation}\label{pb1}
S_\e(u):=\Delta u+u^p-\e \mathcal N(u)=0.
\end{equation}
We will use that
\begin{equation}\label{exponents}
r_\a+q-1=p .
\end{equation}
Let us note that the problem \eqref{pb1} is invariant under the dilations $u\mapsto\lambda^{-\frac{n-2}{2}}u\left(\frac{\cdot}{\lambda}\right)$ and under the Kelvin transform, namely
\[
\mathcal Ku(x):=|x|^{2-n}u\left(\frac{x}{|x|^2}\right).
\]
\noindent\emph{Bubbles.} Let us define
\begin{equation}\label{bubbles}
\begin{gathered}
\U(x)=\gamma_n(1+|x|^2)^{-\frac{n-2}{2}},\qquad \gamma_n=[n(n-2)]^{\frac{n-2}{4}},\\
\U_\lambda(x)=\lambda^{-\frac{n-2}{2}}\U\left(\frac x\lambda\right)=\gamma_n\frac{\lambda^{\frac{n-2}{2}}}{(\lambda^2+|x|^2)^{\frac{n-2}{2}}},\qquad\lambda>0 .
\end{gathered}
\end{equation}
We recall that, by \cite{CGS}, the functions $\U_\lambda$ are all the positive solutions, radial about the origin, of the unperturbed problem
\[
-\Delta \U_\lambda=\U_\lambda^p\qquad\text{in }\R^n
\]
and every other positive solution is a translation of one of them. \ \\
Moreover, the bubbles are exchanged by the Kelvin transform, namely $\mathcal K\U_\lambda=\U_{\lambda^{-1}}$ and their dilation modes are
\[
Z_\lambda:=\lambda\partial_\lambda \U_\lambda=\lambda^{-\frac{n-2}{2}}Z\left(\frac x\lambda\right),\qquad
Z(x):=Z_1(x)=\frac{n-2}{2}\,\frac{|x|^2-1}{|x|^2+1}\,\U(x),
\]
which satisfy 
\begin{equation}\label{propbubb}
-\Delta Z_\lambda=p\U_\lambda^{p-1}Z_\lambda, \qquad |Z_\lambda|\le\frac{n-2}{2}\U_\lambda \qquad \mbox{and} \qquad \mathcal KZ_\lambda=-Z_{\lambda^{-1}}.
\end{equation}
Furthermore, by the nondegeneracy of $\U$ (see for instance \cite{BE}), the only radial solutions of $-\Delta\phi=p\U^{p-1}\phi$ in $\mathcal D^{1,2}(\R^n)$ are the multiples of $Z$. \ \\ Finally, the bubbles are compatible with the nonlocal term; indeed, $I_\a*\U_\lambda^q=\kappa_{n,\a}\U_\lambda^{r_\a}$ for an explicit constant $\kappa_{n,\a}>0$, so that $\mathcal N(\U_\lambda)=\kappa_{n,\a}\U_\lambda^p$ (see Lemma \ref{lem:key}). As a consequence, every single bubble survives the perturbation: $c_\e \U_\lambda$ is an exact solution of \eqref{pb} for a suitable constant $c_\e>1$ (see Lemma \ref{lem:ceps}). \ \\
\smallskip
Now, let us define
\begin{equation}\label{eta}
\eta(\mu):=
\begin{cases}
\mu^{n-2},&3\le n\le5,\\
\mu^4|\log\mu|^{\frac23},&n=6,\\
\mu^{\frac{n+2}{2}},&n\ge7 .
\end{cases}
\end{equation}
Moreover, let $c_\e$ be the constant given by Lemma \ref{lem:ceps} and
\begin{equation}\label{thetaeps}
\tau_\e:=\left(c_\e^{2q-1-p}\,\frac{B_{n,\a}}{A_n}\,\e\right)^{\frac{1}{\a-2}}=\left(\frac{B_{n,\a}}{A_n}\,\e\right)^{\frac{1}{\a-2}}\big(1+\mathcal O(\e)\big),
\end{equation}
where $A_n,B_{n,\a}>0$ are the constants given in \eqref{Andef} and \eqref{Bdef}. \ \\
Our main result is the following.
\begin{theorem}\label{thm:main}
Let $n\ge3$, $2<\a<n$ and $k\ge1$. There exists $\e_1>0$ such that, for every $\e\in(0,\e_1)$, problem \eqref{pb} has two positive solutions in $\DK$ (see Section \ref{sec:sym}), radial and invariant under the Kelvin transform, of the form
\begin{enumerate}[label=(\roman*)]
\item a tower of $2k$ bubbles
\[
u_\e=c_\e\sum_{j=1}^k\big(\U_{\mu_{j,\e}}+\U_{\mu_{j,\e}^{-1}}\big)+\phi_\e,\qquad \mu_{j,\e}=\tau_\e^{2(k-j)+1}\big(1+o(1)\big);
\]
\item a tower of $2k+1$ bubbles
\[
u_\e=c_\e\Big(\U+\sum_{j=1}^k\big(\U_{\mu_{j,\e}}+\U_{\mu_{j,\e}^{-1}}\big)\Big)+\phi_\e,\qquad \mu_{j,\e}=\tau_\e^{2(k-j+1)}\big(1+o(1)\big).
\]
\end{enumerate}
Here the constant $c_\e=1+\frac{(n-2)\kappa_{n,\a}}{4}\,\e+\mathcal O(\e^2)$ is given by Lemma \ref{lem:ceps} and
\[
\|\phi_\e\|\le C\,\eta(\tau_\e) .
\]
Moreover, denoting by $\W_\e:=c_\e^{-1}(u_\e-\phi_\e)$ the sum of the bubbles of the tower in (i) or in (ii), it holds that
\begin{equation}\label{relerr}
\left\|\frac{u_\e}{c_\e\W_\e}-1\right\|_{L^\infty(\R^n)}\le C\,\tau_\e^{-\frac{n-2}{2}}\,\eta(\tau_\e)=o(1)\qquad\text{as }\e\to0 ,
\end{equation}
where $C$ depends only on $n$, $\a$ and $k$.
In both cases the ratio of two consecutive scales is $\tau_\e^2(1+o(1))$.
\end{theorem}
\noindent In particular, for $k=1$, (i) of Theorem \ref{thm:main} gives the two-bubble solution $u_\e=c_\e(\U_{\mu_\e}+\U_{\mu_\e^{-1}})+\phi_\e$, with $\mu_\e=\tau_\e(1+o(1))$ while $(ii)$ gives three bubbles with scales asymptotic to $\tau_\e^2,1,\tau_\e^{-2}$. \ \\
We point out that \eqref{relerr} is an estimate of the relative error, uniform in the whole $\R^n$. In particular, by \eqref{eta}, its right-hand side satisfies
\[
\tau_\e^{-\frac{n-2}{2}}\,\eta(\tau_\e)=
\begin{cases}
\tau_\e^{\frac{n-2}{2}}, & 3\le n\le5,\\[2pt]
\tau_\e^{2}|\log\tau_\e|^{\frac23}, & n=6,\\[2pt]
\tau_\e^{2}, & n\ge7 .
\end{cases}
\]
Hence $c_\e\W_\e$ describes the solution at main order not only near each scale of the tower, but also between two consecutive scales, where two bubbles have the same height and the error of the approximate solution is of the same order as $\W_\e^p$.
\subsection{Main features of the result}\label{sub:features}
Let us highlight three aspects of Theorem \ref{thm:main} that we believe are new.
\begin{itemize}
\item \emph{The selection of the scales.} Each bubble, multiplied by $c_\e$, is an exact solution at every scale; so only the interaction between the bubbles can select the scales. At main order, the reduced problem is a triangular system in which each pair of consecutive bubbles is, up to a dilation, the two-bubble configuration. Therefore, it forces all the ratios between consecutive scales to be asymptotic to the same value $\tau_\e^2$, with $\tau_\e$ given by \eqref{thetaeps}.
\item \emph{The whole range $2<\a<n$.} The nonlocal nonlinearity behaves like $u^{q-1}$ with $q=\frac{n+\a}{n-2}$ and $q<2$ when $\a<n-4$, which is possible only for $n\ge7$. In this range the function $t\mapsto t^{q-1}$ is not Lipschitz near $t=0$, which is the main obstruction to a standard contraction argument. We point out that Lyapunov--Schmidt constructions for upper critical Hartree-type equations usually restrict the order of the Riesz potential. For instance, the assumption $\lambda\le4$ on the exponent of the kernel in \cite{BLTX}, and the assumption $\mu\le4$ in \cite{SYZ}, correspond in our notation to $q\ge2$ (see also \cite{GHP,GMYZ}). The same restriction appears also in \cite{CV}, where Caputo and Vaira construct infinitely many non-radial solutions to a critical Choquard equation with a radial potential. Their solutions have bubbles with the same scale, centred at the vertices of a regular polygon, and the assumption $0<\mu\le4$ on the kernel $|x|^{-\mu}$ corresponds to $q\ge2$, since $\mu=n-\a$. In our case, instead, the bubbles are concentric, they have different scales and the construction also holds for $1<q<2$. The range $q<2$ is considered by Dai, Hu and Peng in \cite{DHP}, in the study of the quantitative stability of the critical Hartree equation. There, for two bubbles, the projected equation is solved in a ball of the energy space by the Schauder--Tychonoff fixed point theorem, since the corresponding map is only H\"older continuous; the multipliers do not vanish, so that this does not give solutions of the equation. A different approach to a critical coupling with low regularity is the variational reduction in \cite{CMP}, where the remainder is obtained by minimization. Here the pointwise bound makes the nonlocal term Lipschitz on the admissible set. The remainder is unique in this set and depends continuously on the scales. We are unaware of other constructions of multi-bubble solutions for second-order equations with an upper critical Hartree nonlinearity in the range $1<q<2$.
\item \emph{An arbitrary number of bubbles.} The number of bubbles is not related to the geometry or to an external parameter: every finite tower exists for $\e$ small. We treat towers of $2k$ and of $2k+1$ bubbles, with $k\ge1$, in a single statement. In the odd case the tower contains a central bubble of scale $1$. It is invariant under the Kelvin transform, while its dilation mode is antisymmetric, so the corresponding projection vanishes identically and the central bubble carries no parameter.
\end{itemize}

\subsection{Strategy of the proof}\label{sub:strategy}
We look for solutions of the form $u_{\e}=c_\e \W+\phi_{\e}$, where $\W$ is the sum of the bubbles of the tower and $c_\e$ is the constant of Lemma \ref{lem:ceps}, for which each single function $c_\e \U_\lambda$ is an exact solution of \eqref{pb}. The towers are therefore genuinely produced by the interaction between the bubbles. We work in the space of radial, Kelvin invariant functions. This removes the translations, halves the number of parameters and in the odd case eliminates the dilation of the central bubble. \ \\
The proof then rests on two main ingredients, which we describe below: the two conditions imposed on the remainder term $\phi_{\e}$ and the extension of the construction from two bubbles to towers. \ \\ \\
\emph{Two conditions on $\phi_{\e}$.} The main technical point is the solution of the projected problem in a set defined by two smallness conditions, $\|\phi\|\le\Lambda\eta$ and $|\phi|\le\delta\W$, where $\eta$ is the size of the error. This set is closed with respect to the Dirichlet norm, and we carry out the contraction in this norm only.
\begin{itemize}
\item \emph{Why the pointwise condition is needed.} The Lipschitz estimate for the nonlocal term involves the function $(I_\a*u^q)u^{q-2}$, with $u=c_\e\W+\phi_{\e}$. When $q<2$ the power $q-2$ is negative and a bound on $\|\phi_{\e}\|$ alone does not prevent $u$ from being much smaller than $\W$, or even from vanishing, at some points. \ \\
Instead, if $|\phi_{\e}|\le\delta\W$, instead, $u$ is pointwise comparable with $\W$ and 
$$(I_\a*\W^q)\W^{q-2}\le C\W^{p-1}$$
for every $2<\a<n$. So the nonlocal term is Lipschitz from $\mathcal D$ to $L^{\frac{2n}{n+2}}(\R^n)$ on this set and the contraction follows from the usual linear theory.
\item \emph{How the energy estimate yields pointwise control.} The fixed point map must preserve the pointwise bound. Smallness in the dual energy norm alone does not give a small relative residual. Where two adjacent bubbles have equal height, their local interaction is comparable to the sum of the two bubbles raised to the power $p$. For instance, on $|x|=1$ we have $\U_\mu=\U_{\mu^{-1}}$, hence
\[
\frac{(\U_\mu+\U_{\mu^{-1}})^p-\U_\mu^p-\U_{\mu^{-1}}^p}{(\U_\mu+\U_{\mu^{-1}})^p}=1-2^{1-p}.
\]
The energy bound overcomes this obstruction. Between the scales of the tower we use a radial lemma, which gives $\frac{|\psi|}{\W}\le C\tau_\e^{-\frac{n-2}{2}}\|\psi\|$. In the core of the innermost bubble we use a local elliptic estimate on balls whose radius, after rescaling, is of order $\tau_\e$: the energy term loses the same factor, while the right-hand side, which is only bounded, contributes with a term of order $\tau_\e^2$ (see Lemma \ref{lem:post}). \ \\
Moreover, since $\|\psi\|\le\Lambda\eta(\tau_\e)$ and $\tau_\e^{-\frac{n-2}{2}}\eta(\tau_\e)\to0$, the pointwise condition is preserved. In addition, we obtain the uniform estimate \eqref{relerr}.
\end{itemize}
The continuity of the solution of the projected problem with respect to the parameters, needed to solve the reduced problem, follows from a compactness argument (see Proposition \ref{prop:phi}). \ \\ \\
\emph{The reduced problem.} The leading terms have order $\tau_\varepsilon^{n-2}=o(\varepsilon)$, since $\varepsilon\asymp\tau_\varepsilon^{\alpha-2}$. The choice of $c_\varepsilon$ cancels the residual of each isolated bubble, and each self-interaction is orthogonal to the corresponding dilation mode. Moreover, differentiating the residual with respect to the scale gives $S_\varepsilon'(\mathcal V_\mu)[Y_\mu]=c_\varepsilon^{-1}\mu\partial_\mu S_\varepsilon(\mathcal V_\mu)$ at fixed $\varepsilon$. By symmetry of the linearized operator, the linear contribution of the remainder to the reduced equation is therefore $O(\eta(\tau_\varepsilon)^2)$. This cancellation is essential for our estimates when $n\ge7$ and $2<\alpha\le(n-2)/2$ (see Subsection~\ref{sub:rem} and Remark~\ref{rem:cancel}). \ \\ \\
\emph{Towers.} For more than two bubbles there are $k$ dilation parameters and $k$ approximate dilation modes, with $k$ multipliers to control. The linearized operator must be inverted uniformly as the ratios between consecutive scales tend to $0$, which requires a blow-up analysis at every scale of the tower and, in the odd case, at the central bubble. \ \\
The pointwise estimate is instead the same as for two bubbles, because Lemma \ref{lem:post} is proved directly for a tower with a finite number of bubbles. Finally, the reduced problem is solved by a degree argument, using its triangular structure: the interaction of two consecutive bubbles enters with opposite signs in the corresponding two equations.

\subsection*{Organization of the paper}
In Section \ref{sec:reduction} we recall the bubbles, the Kelvin transform and the space $\DK$ of radial Kelvin invariant functions, we introduce the ansatz and we split \eqref{pb} into a projected problem and a finite dimensional equation. Sections \ref{sec:error}--\ref{sec:reduced} contain the detailed proof for two bubbles. In particular, in Section \ref{sec:error} we estimate the error of the approximate solution, in Section \ref{sec:linear} we develop the linear theory in $\DK$ and in Section \ref{sec:projected} we solve the projected problem in the set defined by the two conditions above, after proving the pointwise estimate for a tower with a finite number of bubbles, and we show the continuity with respect to the parameter. In Section \ref{sec:reduced} we compute the projections of the local and of the nonlocal interaction, we estimate the remainder term, pointing out the cancellations which are needed and we solve the reduced equation. Finally, in Section \ref{sec:tower} we describe the new steps needed for towers with an arbitrary number of bubbles: the localization of the tower, the uniform invertibility of the linearized operator, the control of the multipliers and the reduced system. The Appendix collects some elementary inequalities and a compactness lemma.

\section{The reduction procedure}\label{sec:reduction}
\subsection{Preliminaries}
Let $\mathcal D:=D^{1,2}(\mathbb R^n)$ be the completion of $C^\infty_c(\mathbb R^n)$
with respect to the norm induced by
\[\langle u,v\rangle:=\int_{\mathbb R^n}\nabla u\cdot\nabla v,\qquad \|u\|:=\Big(\int_{\mathbb R^n}|\nabla u|^2\Big)^{\frac12}.\]
For $r\in[1,+\infty)$ the space $L^r(\mathbb R^n)$ is equipped with the standard norm
$$\|u\|_r=\left(\int_{\mathbb R^n}|u|^r\right)^{1/r}.$$
We set $2^*:=\frac{2n}{n-2}$ and $s:=\frac{2n}{n+2}$.
Let $i^*:L^{s}(\mathbb R^n)\to\mathcal D$ be the adjoint operator of the embedding $i:\mathcal D\hookrightarrow L^{2^*}(\mathbb R^n)$, i.e.
\begin{equation}\label{i*}
u=i^*(g)\quad\Longleftrightarrow\quad \langle u,\varphi\rangle=\int_{\mathbb R^n}g(x)\,\varphi(x)\,dx\quad\text{for all }\varphi\in\mathcal D. 
\end{equation}
The operator $i^*$ is continuous, since
\[\|i^*(g)\|\le {\color{black}S^{-\frac12}}\|g\|_{s},\]
where $S$ is the best constant for the Sobolev embedding. \ \\
Since we are looking for positive solutions to \eqref{pb1} , we set
\[f(u):=(u^+)^p,\qquad \mathcal N(u):=\big(I_\alpha*(u^+)^q\big)(u^+)^{q-1}.\]
Then problem \eqref{pb1} can be rewritten as
\begin{equation}\label{pb3}
u=i^*\big(f(u)-\varepsilon\mathcal N(u)\big),\qquad u\in\mathcal D .
\end{equation}
The right-hand side is well defined. Indeed, if $u\in L^{2^*}(\mathbb R^n)$ then $(u^+)^q\in L^{\frac{2n}{n+\alpha}}$. By the Hardy-Littlewood-Sobolev inequality, $I_\alpha*(u^+)^q\in L^{\frac{2n}{n-\alpha}}$. Moreover $(u^+)^{q-1}\in L^{\frac{2n}{\alpha+2}}$. \ \\
Since $\frac{n-\alpha}{2n}+\frac{\alpha+2}{2n}=\frac{n+2}{2n}$, H\"older's inequality gives
\begin{equation}\label{HLS}
\big\|(I_\a*g)h\big\|_{s}\le C\|g\|_{\frac{2n}{n+\a}}\|h\|_{\frac{2n}{\a+2}},\qquad\text{in particular}\qquad \|\mathcal N(u)\|_{s}\le C\|u\|_{2^*}^{2q-1}.
\end{equation}
We recall the bubbles $\U_\lambda$ and their dilation modes $Z_\lambda$ introduced in Section 1 (see \eqref{bubbles}).
\begin{lemma}\label{lem:key}
For every $\lambda>0$,
\begin{equation}\label{standardChoquard}
I_\alpha*\U_\lambda^q=\kappa_{n,\alpha}\U_\lambda^{r_\alpha},\qquad
\kappa_{n,\a}=\gamma_n^{\frac{2\a}{n-2}}\,\frac{\pi^{\frac n2}\,\Gamma(\frac\a2)}{\Gamma(\frac{n+\a}{2})}>0
\end{equation}
and consequently, by \eqref{exponents},
\begin{equation}\label{NU}
\mathcal N(\U_\lambda)=\kappa_{n,\a}\,\U_\lambda^{p}.
\end{equation}
\end{lemma}
\begin{proof}
The identity 
$$I_\a*(1+|\cdot|^2)^{-\frac{n+\a}{2}}=C\,(1+|x|^2)^{-\frac{n-\a}{2}}$$ follows directly from the conformal invariance of the Hardy-Littlewood-Sobolev functional (see \cite{L}). Evaluating at $x=0$,
\begin{equation}\label{cost}
\begin{aligned}
C&=\int_{\R^n}\frac{dy}{|y|^{n-\a}(1+|y|^2)^{\frac{n+\a}{2}}}=|\mathbb{S}^{n-1}| \int_{0}^{+\infty} \frac{r^{\alpha-1}}{(1+r^{2})^{\frac{n+\alpha}{2}}} \ dr \\
&= \frac{|\mathbb{S}^{n-1}|}{2} \frac{\Gamma(\frac{\alpha}{2}) \Gamma(\frac{n}{2})}{\Gamma \left(\frac{n+\alpha}{2}\right)} = \frac{\pi^{\frac{n}{2}}\Gamma(\frac{\alpha}{2})}{\Gamma \left(\frac{n+\alpha}{2}\right)} = \gamma_{n}^{-q} \int_{\mathbb{R}^{n}} \U^{q}\, dx .
\end{aligned}
\end{equation}
Moreover, since
$$\U^q=\gamma_n^q(1+|x|^2)^{-\frac{n+\a}{2}}, \ \ \ \U^{r_\a}=\gamma_n^{r_\a}(1+|x|^2)^{-\frac{n-\a}{2}}$$
and $q-r_\a=\frac{2\a}{n-2}$, we get \eqref{standardChoquard} for $\lambda=1$. The general case follows by scaling.
\end{proof}

\begin{lemma}\label{lem:ceps}
For $\e>0$ small the equation
\begin{equation}\label{eqc}
c^p-c-\e\,\kappa_{n,\a}\,c^{2q-1}=0
\end{equation}
has a unique solution $c_\e \to 1$ as $\e \to 0$ and
\begin{equation}\label{expansion}
c_\e=1+\frac{\kappa_{n,\a}}{p-1}\,\e+\mathcal O(\e^2)=1+\frac{(n-2)\kappa_{n,\a}}{4}\,\e+\mathcal O(\e^2).
\end{equation}
Moreover, for every $\lambda>0$ the function $c_\e \U_\lambda$ is a solution of \eqref{pb1}.
\end{lemma}
\begin{proof}
Dividing \eqref{eqc} by $c$, we get 
$$G(c,\e):=c^{p-1}-1-\e\kappa c^{2q-2}=0.$$ 
Therefore, since $G(1,0)=0$ and $\partial_cG(1,0)=p-1\neq0$, the implicit function theorem gives the solution and also its expansion as in \eqref{expansion}. \ \\
Moreover, since $\mathcal N$ is homogeneous of degree $2q-1$, \eqref{NU} gives
\[
S_\e(c\U_\lambda)=-c\U_\lambda^p+c^p\U_\lambda^p-\e c^{2q-1}\kappa \U_\lambda^p=\big(c^p-c-\e\kappa c^{2q-1}\big)\U_\lambda^p,
\]
{\color{black}For $c$ in a fixed sufficiently small neighbourhood of $1$, this vanishes exactly for $c=c_\e$.}
\end{proof}


\subsection{The symmetric setting}\label{sec:sym}
Let $\mathcal K$ be the Kelvin transform, $\mathcal K u(x):=|x|^{2-n}u\big(x^*\big)$ and set
\begin{equation}\label{kelvinstuff}
\mathcal K^\sharp g(x):=|x|^{-n-2}g(x^*),\qquad x^*:=\frac{x}{|x|^2}.
\end{equation}
Then $\mathcal K$ is a linear isometry of $\mathcal D$, and $\mathcal K^\sharp$ is a linear
isometry of $L^{s}(\mathbb R^n)$. Since
$\Delta(\mathcal K u)=\mathcal K^\sharp(\Delta u)$, one has
\begin{equation}\label{Kistar}
\mathcal K\, i^*(g)=i^*\big(\mathcal K^\sharp g\big).
\end{equation}
Moreover, a direct computation gives
\[f(\mathcal K u)=\mathcal K^\sharp f(u),\qquad\mathcal N(\mathcal K u)=\mathcal K^\sharp\mathcal N(u),\qquad S_\e(\mathcal Ku)=\mathcal K^\sharp S_\e(u).\]
Let
\[ \DK:=\{\phi\in\mathcal D:\ \phi \text{ is radial and } \mathcal K\phi=\phi\} \ \ \mbox{which is a closed subspace of} \ \mathcal D.\]
By \eqref{Kistar}, $\DK$ is also invariant under the map $u\mapsto i^*(f(u)-\varepsilon\mathcal N(u))$ and so we can solve \eqref{pb3} in $\DK$. \ \\
Furthermore, we have $\mathcal K\U_\lambda=\U_{\lambda^{-1}}$ and, differentiating in $\lambda$, it is easy to get that $\mathcal KZ_\lambda=-Z_{\lambda^{-1}}$. \ \\
In addition, since $\int_{\R^n}(\mathcal K^\sharp g)(\mathcal Kh)=\int_{\R^n}gh$, for every $u\in\DK$ we get
\begin{equation}\label{kelvinproj}
\int_{\R^n}S_\e(u)Z_{\mu^{-1}}\,dx=-\int_{\R^n}S_\e(u)Z_\mu\,dx .
\end{equation}
In the same way, for every $\phi\in\DK$, we get that
$$\langle\phi,Z_{\mu^{-1}}\rangle=\langle\mathcal K\phi,\mathcal KZ_{\mu^{-1}}\rangle=-\langle\phi,Z_\mu\rangle.$$
We first state the following remark, which will be useful in the sequel to estimate the various interaction terms.

\begin{remark}\label{rem:regions}
For $0<\mu<1$, we have $\U_\mu\ge \U_{\mu^{-1}}$ if and only if $|x|\le1$. Moreover, if $g=\mathcal K^\sharp g$, then
\begin{equation}\label{kelvinsplit}
\int_{\R^n\setminus\ \mathbb{B}_{1}(0)}|g|^s\,dx=\int_{\mathbb{B}_{1}(0)}|g|^s\,dx .
\end{equation}
\end{remark}
\subsection{The ansatz}
For $0<\mu<1$ we set 
\begin{equation}\label{W}
\W_\mu:=\U_\mu+\U_{\mu^{-1}}
\end{equation}
and we look for a solution to \eqref{pb3} of the form
\begin{equation}\label{sol}
u_\e=\mathcal V_\mu+\phi_{\e},\qquad \mathcal V_\mu:=c_\e \W_\mu=c_\e\big(\U_\mu+\U_{\mu^{-1}}\big)\in\DK,
\end{equation}
where $c_\e$ is given by Lemma \ref{lem:ceps}. \ \\
Since both $c_\e \U_\mu$ and $c_\e \U_{\mu^{-1}}$ are exact solutions, the error of the ansatz comes only from the interaction between the two bubbles. \ \\
Let us define the following function
\begin{equation}\label{Ymu}
Y_\mu:=\mu\,\partial_\mu \W_\mu=Z_\mu-Z_{\mu^{-1}}
\end{equation}
which belongs to $\DK$, since $\mathcal KZ_\lambda=-Z_{\lambda^{-1}}$. \ \\
Therefore, we look for $\phi$ in the space
\[
K_\mu^\perp:=\{\phi\in\DK:\ \langle\phi,Y_\mu\rangle=0\}\qquad\text{and we set}\qquad K_\mu:=\mathrm{span}\{Y_\mu\}.
\]
Since $-\Delta Z_\mu=p\U_\mu^{p-1}Z_\mu$ and $\langle\phi,Z_{\mu^{-1}}\rangle=-\langle\phi,Z_\mu\rangle$ for every $\phi\in\DK$, we have
\begin{equation}\label{ortho}
\langle\phi,Y_\mu\rangle=2\langle\phi,Z_\mu\rangle=2p\int_{\R^n}\U_\mu^{p-1}Z_\mu\,\phi\,dx\qquad\text{for every }\phi\in\DK .
\end{equation}
Hence, in $\DK$, orthogonality to $Y_\mu$ is equivalent to orthogonality to $Z_\mu$.

\begin{remark}
The choice of the single direction $Y_\mu$ is explained by the nondegeneracy of the bubble: the solutions of $-\Delta\psi=p\U_\lambda^{p-1}\psi$ in $\mathcal D$ are spanned by $Z_\lambda$ and, for all $j=1,\dots,n$, by $\partial_{x_j}\U_\lambda$ (see for instance \cite{BE}). In our setting:
\begin{itemize}
\item radial symmetry rules out the translations $\partial_{x_j}\U_\lambda$;
\item Kelvin symmetry identifies the two dilations $Z_\mu$ and $Z_{\mu^{-1}}$, leaving the single direction $Y_\mu$.
\end{itemize}
{\color{black}The direction $Y_\mu$ describes the remaining approximate dilation degeneracy of the two-bubble configuration. General dilations do not preserve the fixed Kelvin-invariant space $\DK$. The reduced equation determines $\mu$.}
\end{remark}
\subsection{An equivalent system}
Let $\Pi_\mu:\DK\to K_\mu$ and
$\Pi_\mu^\perp:\DK\to K_\mu^\perp$ be the orthogonal projections
\[
\Pi_\mu(\phi)=\frac{\langle\phi,Y_\mu\rangle}{\|Y_\mu\|^2}\,Y_\mu,\qquad
\Pi_\mu^\perp(\phi)=\phi-\Pi_\mu(\phi).
\]
Since we look for a solution of the form $\mathcal V_\mu+\phi$, equation \eqref{pb3} can be
rewritten as the following system of two equations
\begin{equation}\label{1eq}
\Pi_\mu^\perp\big[\mathcal L_\mu(\phi)-\mathcal E_\mu-\mathcal R_\mu(\phi)\big]=0
\end{equation}
and
\begin{equation}\label{2eq}
\Pi_\mu\big[\mathcal L_\mu(\phi)-\mathcal E_\mu-\mathcal R_\mu(\phi)\big]=0 .
\end{equation}
Here the linear operator $\mathcal L_\mu$ is
\begin{equation}\label{lin}
\mathcal L_\mu(\phi)=\phi-i^*(f'(\mathcal V_\mu)\phi), \qquad \mbox{with} \qquad  f'(\mathcal V_\mu)=p\mathcal V_\mu^{p-1};
\end{equation}
the error term $\mathcal E_\mu$ is
\begin{equation}\label{err}
\mathcal E_\mu=i^*\big(f(\mathcal V_\mu)-\varepsilon\mathcal N(\mathcal V_\mu)\big)-\mathcal V_\mu
\end{equation}
and the nonlinear term $\mathcal R_\mu$ is
\begin{equation}\label{nonlin}
\mathcal R_\mu(\phi)
= i^*\Big(f(\mathcal V_\mu+\phi)-f(\mathcal V_\mu)-f'(\mathcal V_\mu)\phi\Big)
-\varepsilon\, i^*\Big(\mathcal N(\mathcal V_\mu+\phi)-\mathcal N(\mathcal V_\mu)\Big).
\end{equation}
We point out that the operators $\mathcal L_\mu$ and $\mathcal R_\mu$ map $\DK$ into itself and $\mathcal E_\mu\in\DK$. \ \\
Let us start with solving equation \eqref{1eq}. 

\section{The estimate of the error}\label{sec:error}
\begin{proposition}\label{prop:error}
Let $n\ge3$, $2<\a<n$ and $C_0>0$. There exist $C,\mu_0,\e_0>0$ such that, for every $\mu\in(0,\mu_0)$ and $\e\in(0,\e_0)$ with $\e\le C_0\mu^{\a-2}$, it holds 
\begin{equation}\label{errfin}
\|\mathcal E_\mu\|\le C\,\eta(\mu).
\end{equation}
In particular, 
$$\|\mathcal E_\mu\|=\mathcal O\big(\mu^{\frac{n-2}{2}+\sigma}\big)$$
for every $\sigma\in \left(0,\frac12\right]$.
\end{proposition}
\begin{proof}
First of all, using the definition of $\mathcal V_{\mu}, \W_{\mu}$ as in \eqref{sol} and the definition of $\mathcal N(\U_{\lambda})$ as in \eqref{nonlocalterm}, we can observe that 
\begin{equation}\label{SV}
S_{\e}(\mathcal V_{\mu}) = \Delta \mathcal V_{\mu} + \mathcal V_{\mu}^{p} - \e \mathcal N(\mathcal V_{\mu}) = c^{p}_{\e} R_{p}(\mu) - \e c_{\e}^{2q-1} R_{\mathcal N}(\mu), 
\end{equation}
where 
\begin{equation}\label{Rpmu1}
R_{p}(\mu):= (\U_{\mu}+\U_{\mu^{-1}})^{p}-\U_{\mu}^{p} - \U_{\mu^{-1}}^{p}
\end{equation}
and
\begin{equation}\label{Rnmu1}
R_{\mathcal N}(\mu) := \mathcal N(\U_{\mu}+\U_{\mu^{-1}})-\mathcal N(\U_{\mu})-\mathcal N(\U_{\mu^{-1}}).
\end{equation}
Now, we recall that $\mathcal E_{\mu} : = i^{*}(S_{\e}(\mathcal V_{\mu}))$ and so
\begin{equation}
\| \mathcal E_{\mu} \|= \| i^{*}(S_{\e}(\mathcal V_{\mu}))\| \leq {\color{black}S^{-\frac12}} \| S_{\e}(\mathcal V_{\mu})\|_{L^{s}(\R^{n})}.
\end{equation}
Therefore, in order to get the claim we need to estimate the $L^{s}$-norm on $\R^{n}$ of $S_{\e}(\mathcal V_{\mu})$. We note that
\begin{equation}
\| S_{\e}(\mathcal V_{\mu})\|_{L^{s}(\R^{n})} \leq c^{p}_{\e} \underbrace{\| R_{p}(\mu) \|_{L^{s}(\R^{n})}}_{(I_1)} + \e c_{\e}^{2q-1} \underbrace{\| R_{\mathcal N}(\mu) \|_{L^{s}(\R^{n})}}_{(I_2)}.
\end{equation}
Let us start with the estimate of the term $(I_1)$. In particular, using \eqref{elem2} of Lemma \ref{Lemma} and Remark \ref{rem:regions}, we get that
\begin{equation}\label{Rpmu}
\begin{aligned}
\| R_{p}(\mu) \|^{s}_{L^{s}(\R^{n})}& = \int_{\mathbb{R}^{n}} \Bigg[(\U_{\mu}+\U_{\mu^{-1}})^{p}-\U_{\mu}^{p}-\U_{\mu^{-1}}^{p}\Bigg]^{\frac{2n}{n+2}} 
\\&= \int_{\mathbb{B}_{1}(0)} \Bigg[(\U_{\mu}+\U_{\mu^{-1}})^{p}-\U_{\mu}^{p}-\U_{\mu^{-1}}^{p}\Bigg]^{\frac{2n}{n+2}}\\&\quad+ \int_{\mathbb{R}^{n} \setminus\mathbb{B}_{1}(0)} \Bigg[(\U_{\mu}+\U_{\mu^{-1}})^{p}-\U_{\mu}^{p}-\U_{\mu^{-1}}^{p}\Bigg]^{\frac{2n}{n+2}}
\\& \lesssim \int_{\mathbb{B}_{1}(0)} (\U_{\mu}^{p-1}\U_{\mu^{-1}})^{\frac{2n}{n+2}} \ dx+  \int_{\mathbb{R}^{n} \setminus \mathbb{B}_{1}(0)} (\U_{\mu^{-1}}^{p-1}\U_{\mu})^{\frac{2n}{n+2}} \ dx \\&\lesssim  \underbrace{\int_{\mathbb{B}_{1}(0)} (\U_{\mu}^{p-1}\U_{\mu^{-1}})^{\frac{2n}{n+2}} \ dx}_{\mathfrak J_{\mu}}.
\end{aligned}
\end{equation}
Now, letting, as usual, $s=\frac{2n}{n+2}$, we obtain that
\begin{equation}
\mathfrak J_{\mu}= \int_{\mathbb{B}_{1}(0)} (\U_{\mu}^{p-1}\U_{\mu^{-1}})^{s} \ dx = \gamma_{n}^{ps} \mu^n\int_{\mathbb{B}_1(0)}\frac{dx}{(\mu^2+|x|^2)^{2s} (1+\mu^2|x|^2)^{\frac{n-2}{2}s}}.
\end{equation}
The change of variables $x=\mu y$, followed by polar
coordinates, yields
\[{\color{black}\mathfrak J_{\mu}\leq\gamma_n^{ps}|\mathbb S^{n-1}|\mu^{2n-4s}\int_0^{1/\mu}\frac{r^{n-1}}{(1+r^2)^{2s}}\,dr.}\]
For $0<\mu<1$, splitting the last integral at $r=1$, we have
\[\int_0^{1/\mu}\frac{r^{n-1}}{(1+r^2)^{2s}}\,dr\leq\frac1n+\int_1^{1/\mu}r^{n-1-4s}\,dr.\]
Moreover,
\[\int_1^{1/\mu}r^{n-1-4s}\,dr=
\begin{cases}
\displaystyle\frac{1-\mu^{4s-n}}{4s-n},& n<4s,\\[6pt]\displaystyle\log\frac1\mu,& n=4s,\\[6pt]\displaystyle\frac{\mu^{-(n-4s)}-1}{n-4s},& n>4s.
\end{cases}\]
Since
\[n-4s=\frac{n(n-6)}{n+2},\qquad2n-4s=\frac{2n(n-2)}{n+2},\]
it follows that
\begin{equation}
\mathfrak J_{\mu}=\begin{cases}\mathcal O\!\left(\mu^{\frac{2n(n-2)}{n+2}}\right),& 3\leq n\leq5,\\[4pt]
\mathcal O\!\left(\mu^6|\log\mu|\right),& n=6,\\[4pt]
\mathcal O(\mu^n),& n\geq7.
\end{cases}
\end{equation}
Therefore 
\begin{equation}
\| R_{p}(\mu)\|_{L^{s}(\R^{n})} \lesssim \eta(\mu).
\end{equation}
Now, we have to estimate the term $(I_2)$. Firstly, recalling the definition of the nonlocal term in \eqref{nonlocalterm}, we get that
\begin{equation}\label{errnl}
\begin{aligned}
R_{\mathcal N}(\mu) & = (I_{\alpha} * R_{q}(\mu))\W^{q-1}_{\mu} + (I_{\alpha} * \U^{q}_{\mu})\W^{q-1}_{\mu} + (I_{\alpha} * \U^{q}_{\mu^{-1}})\W^{q-1}_{\mu} 
\\& -  (I_{\alpha} * \U^{q}_{\mu})\U^{q-1}_{\mu} -  (I_{\alpha} * \U^{q}_{\mu^{-1}})\U^{q-1}_{\mu^{-1}}, 
\end{aligned}
\end{equation}
where 
$$R_{q}(\mu) : = (\U_{\mu}+\U_{\mu^{-1}})^{q} - \U^{q}_{\mu} - \U^{q}_{\mu^{-1}}.$$
Furthermore, using Lemma \ref{lem:key}, we can rewrite \eqref{errnl} as follows
\begin{equation}\label{RNMU}
R_{\mathcal N}(\mu) = \kappa_{n,\alpha} \underbrace{\U_{\mu}^{r_{\alpha}} [\W^{q-1}_{\mu} - \U^{q-1}_{\mu}]}_{(T_1)}+ \kappa_{n,\alpha} \underbrace{\U^{r_{\alpha}}_{\mu^{-1}}  [\W^{q-1}_{\mu} - \U^{q-1}_{\mu^{-1}}]}_{(T_2)}  + \underbrace{(I_{\alpha} * R_{q}(\mu)) \W^{q-1}_{\mu}}_{(T_3)}
\end{equation}
and so
\begin{equation}
\| R_{\mathcal N}(\mu) \|_{L^{s}(\R^{n})} \lesssim \| T_{1} \|_{L^{s}(\R^{n})} +  \| T_{2} \|_{L^{s}(\R^{n})} +  \| T_{3} \|_{L^{s}(\R^{n})}.
\end{equation}
By the Kelvin invariance, $T_2=\mathcal K^\sharp T_1$, and since $\mathcal K^\sharp$ is an isometry of $L^s(\R^n)$ we have $\|T_2\|_s=\|T_1\|_s$. Therefore in order to estimate $(I_2)$ it is enough to estimate $T_1$ and $T_3$. \ \\
Let us start with the estimate of the term $T_1$. In particular
\begin{equation*}
\| T_{1} \|^{s}_{L^{s}(\R^{n})} = \underbrace{\int_{\mathbb{B}_{1}(0)} [(\U_{\mu}^{r_{\alpha}} (\W^{q-1}_{\mu} - \U^{q-1}_{\mu})]^{s} \ dx}_{(*)} + \underbrace{\int_{\R^{n} \setminus \mathbb{B}_{1}(0)} [(\U_{\mu}^{r_{\alpha}} (\W^{q-1}_{\mu} - \U^{q-1}_{\mu})]^{s} \ dx}_{(**)}.
\end{equation*}
In order to estimate $(*)$ we can just observe that, using \eqref{elem1} of Lemma \ref{Lemma} and Remark \ref{rem:regions}, 
$$(*) \lesssim \int_{\mathbb{B}_{1}(0)} (\U_{\mu}^{p-1} \U_{\mu^{-1}})^{s} \ dx = \mathfrak J_{\mu}.$$
Instead, since $\W_\mu\le2\U_{\mu^{-1}}$ outside $\mathbb B_1(0)$, by \eqref{kelvinsplit} we get
\[
(**) \lesssim \int_{\mathbb{B}_{1}(0)}\big(\U_{\mu^{-1}}^{r_\a}\U_\mu^{q-1}\big)^s\,dx .
\]
Now, we note that, in $\mathbb{B}_{1}(0)$ we have 
$$\U_{\mu^{-1}}^{r_\a}\lesssim \mu^{\frac{n-\a}{2}} \ \ \ \mbox{and} \ \ \ \ \U_\mu^{q-1}=\gamma_n^{q-1}\frac{\mu^{\frac{\a+2}{2}}}{(\mu^2+|x|^2)^{\frac{\a+2}{2}}}.$$
Moreover, if we define $\beta:=s\frac{\a+2}{2}$, since $s\frac{n-\a}{2}+\beta=n$, the change of variables $x=\mu y$ gives
\[
\int_{\mathbb{B}_{1}(0)}\big(\U_{\mu^{-1}}^{r_\a}\U_\mu^{q-1}\big)^s\,dx\lesssim \mu^{2n-2\beta}\int_{|y|\le\frac1\mu}\frac{dy}{(1+|y|^2)^{\beta}} .
\]
Now $2\beta>n$ if and only if $\a>\frac{n-2}{2}$, and $2n-2\beta=s(n-\a)=\frac{2n(n-\a)}{n+2}$. The last integral is bounded if $2\beta>n$, it is $\mathcal O(|\log\mu|)$ if $2\beta=n$, and it is $\mathcal O(\mu^{2\beta-n})$ if $2\beta<n$. Therefore
\[
(**) \lesssim 
\begin{cases}
\mu^{\frac{2n(n-\a)}{n+2}} & \a>\frac{n-2}{2},\\[2pt]
\mu^{n}|\log\mu| & \a=\frac{n-2}{2},\\[2pt]
\mu^{n} & \a<\frac{n-2}{2}.
\end{cases}
\]
So, we can conclude that 
\[
\|T_1\|_{L^s(\R^n)}\lesssim
\begin{cases}
\eta(\mu)+\mu^{\,n-\a}, & \a>\frac{n-2}{2},\\[4pt]
\eta(\mu)\,|\log\mu|^{\frac{n+2}{2n}}, & \a=\frac{n-2}{2},\\[4pt]
\eta(\mu), & \a<\frac{n-2}{2}.
\end{cases}
\]
Since $\a>2$, the last two cases occur only if $\frac{n-2}{2}>2$, that is $n\ge7$, where $\eta(\mu)=\mu^{\frac{n+2}{2}}$. \ \\
Instead, using the generalized Hölder inequality and the Hardy-Littlewood-Sobolev inequality we can estimate the term $(T_3)$ as follows
\[
\|T_3\|_{L^s(\R^n)}\le\big\|I_\a*R_q(\mu)\big\|_{L^{\frac{2n}{n-\a}}(\R^n)}\,\big\|\W_\mu^{q-1}\big\|_{L^{\frac{2n}{\a+2}}(\R^n)}
\lesssim\|R_q(\mu)\|_{L^{s_\a}(\R^n)},
\]
since 
$$\|\W_\mu^{q-1}\|_{L^{\frac{2n}{\a+2}}}=\|\W_\mu\|_{L^{2^*}}^{q-1}\le\big(2\|\U\|_{L^{2^*}}\big)^{q-1} < +\infty$$
where $s_{\alpha} : = \frac{2n}{n+\a}$. \ \\
Thus we are reduced to estimating $R_q(\mu)$ in $L^{s_\a}(\R^n)$. \ \\
Therefore, by \eqref{elem2} of Lemma \ref{Lemma} and using Remark \ref{rem:regions}, one has
\[
0\le R_q(\mu)\lesssim \U_\mu^{q-1}\U_{\mu^{-1}}\ \ \text{in}\qquad \mathbb{B}_{1}(0) \qquad \mbox{and} \qquad
0\le R_q(\mu)\lesssim \U_{\mu^{-1}}^{q-1}\U_\mu\ \ \text{in}\qquad \R^n\setminus\mathbb{B}_{1}(0) .
\]
These functions have total degree $q$. The map $g\mapsto|x|^{-(n+\a)}g\left(\frac{x}{|x|^2}\right)$ is an isometry of $L^{s_\a}(\R^n)$, exchanges $\mathbb{B}_{1}(0)$ and $\R^n\setminus\mathbb{B}_{1}(0)$ and sends $\U_{\mu^{-1}}^{q-1}\U_\mu$ to $\U_\mu^{q-1}\U_{\mu^{-1}}$. Hence
\[
\|R_q(\mu)\|_{L^{s_\a}(\R^n)}^{s_\a}\lesssim\int_{\mathbb{B}_{1}(0)}\big(\U_\mu^{q-1}\U_{\mu^{-1}}\big)^{s_\a}\,dx .
\]
Moreover, in $\mathbb{B}_{1}(0)$, we have 
$$\U_{\mu^{-1}}\le\gamma_n\mu^{\frac{n-2}{2}} \ \ \ \mbox{and} \ \ \ \ \U_\mu^{q-1}=\gamma_n^{q-1}\mu^{\frac{\a+2}{2}}(\mu^2+|x|^2)^{-\frac{\a+2}{2}}.$$
Therefore, letting
\[
\mathfrak a:=s_\a\,\frac{\a+2}{2}=\frac{n(\a+2)}{n+\a},\qquad\mathfrak b:=s_\a\,\frac{n-2}{2}=\frac{n(n-2)}{n+\a},\qquad\mathfrak a+\mathfrak b=n,
\]
and using the change of variables $x=\mu y$, we can easily derive that 
\[
\int_{\mathbb{B}_{1}(0)}\big(\U_\mu^{q-1}\U_{\mu^{-1}}\big)^{s_\a}\,dx\lesssim\mu^{2\mathfrak b}\int_{|y|\le\frac1\mu}\frac{dy}{(1+|y|^2)^{\mathfrak a}} .
\]
Now $2\mathfrak a>n$ if and only if $\a>n-4$. The last integral is bounded if $2\mathfrak a>n$, it is $\mathcal O(|\log\mu|)$ if $2\mathfrak a=n$, and it is $\mathcal O(\mu^{2\mathfrak a-n})$ if $2\mathfrak a<n$. Since $\frac{2\mathfrak b}{s_\a}=n-2$ and $\frac{n}{s_\a}=\frac{n+\a}{2}$, we can conclude that
\[
\|T_3\|_{L^s(\R^n)}\lesssim\|R_q(\mu)\|_{L^{s_\a}(\R^n)}\lesssim
\begin{cases}
\mu^{n-2}, & \a>n-4,\\[4pt]
\mu^{n-2}\,|\log\mu|^{\frac{n+\a}{2n}}, & \a=n-4,\\[4pt]
\mu^{\frac{n+\a}{2}}, & 2<\a<n-4 .
\end{cases}
\]
The last two cases occur only if $n\ge7$. In all cases $\|T_3\|_{L^s(\R^n)}\lesssim\eta(\mu)$. \ \\
Finally,
\[
(I_2)\lesssim\eta(\mu)+\mu^{n-\a}+\mu^{\frac{n+2}{2}}|\log\mu| .
\]
Since $\e\le C_0\mu^{\a-2}$, and $\mu^{n-2}\le\eta(\mu)$, $\mu^{\frac{n+2}{2}}\le\eta(\mu)$ for every $n\ge3$, we get
\begin{equation}
\e\,\eta(\mu)\le\eta(\mu), \qquad \e\,\mu^{n-\a}\le C_0\,\mu^{n-2}\le C_0\,\eta(\mu)
\end{equation}
and
\begin{equation}
\e\,\mu^{\frac{n+2}{2}}|\log\mu|\le C_0\,\mu^{\a-2}|\log\mu|\,\mu^{\frac{n+2}{2}}\lesssim\eta(\mu),
\end{equation}
where in the last inequality we used that $\mu^{\a-2}|\log\mu|\to0$, because $\a>2$. Hence, putting together the fact that $\e(I_2)\lesssim\eta(\mu)$ and $(I_1)\lesssim\eta(\mu)$, we obtain
\[
\|\mathcal E_\mu\|\lesssim(I_1)+\e(I_2)\lesssim\eta(\mu).
\]
which is precisely \eqref{errfin}. Finally, with a straightforward computation one can get that $\eta(\mu)\lesssim\mu^{\frac{n-2}{2}+\sigma}$ for every $\sigma\in\left(0,\frac12\right]$ and the claim follows.
\end{proof}

\section{The linear theory}\label{sec:linear}
\noindent Let us recall some facts which will be useful throughout the paper. In particular, on $K_\mu^\perp$ we consider the operator \eqref{lin} composed with $\Pi_\mu^\perp$; with a slight abuse of notation we still denote it by $\mathcal L_\mu:K_\mu^\perp\to K_\mu^\perp$, that is
\[
\mathcal L_\mu(\phi):=\Pi^\perp_\mu\Big\{\phi-i^*\big[f'(\mathcal V_\mu)\phi\big]\Big\},\qquad f'(\mathcal V_\mu)=p\,c_\e^{p-1}\W_\mu^{p-1}.
\]
Firstly, we state the following result which is a preliminary result necessary to the following considerations.
\begin{lemma}\label{lem:prelim}
Let $0<\mu<1$ and $\e>0$ small. 
Then
\begin{enumerate}[label=(\alph*)]
\item\label{prel:a} for every $\phi\in{\color{black}\DK}$,
\[
\langle\phi,Y_\mu\rangle=2\langle\phi,Z_\mu\rangle=p\int_{\R^n}\big(\U_\mu^{p-1}Z_\mu-\U_{\mu^{-1}}^{p-1}Z_{\mu^{-1}}\big)\phi\,dx ;
\]
\item\label{prel:b} $\|Y_\mu\|^2=2\|Z\|^2+\mathcal O(\mu^{n-2})$;
\item\label{prel:c} if we define the following function
\begin{equation}\label{Gmu}
G_\mu:=f'(\mathcal V_\mu)Y_\mu-p\big(\U_\mu^{p-1}Z_\mu-\U_{\mu^{-1}}^{p-1}Z_{\mu^{-1}}\big),
\end{equation}
it holds that
$$\|G_\mu\|_{L^s(\R^n)}\le C\big(\e+\eta(\mu)\big),$$
where $C$ is a constant independent of $\mu$ and $\e$.
\end{enumerate}
\end{lemma}

\begin{proof} \ \\
\begin{enumerate}[label=(\alph*)] 
\item This is \eqref{ortho}, since $\mathcal K\phi=\phi$, $\mathcal K\U_\mu=\U_{\mu^{-1}}$ and $\mathcal KZ_\mu=-Z_{\mu^{-1}}$.
\item First of all we recall the definition of $Y_{\mu}$ as in \eqref{Ymu} and so, we have that
$$\|Y_\mu\|^2=\|Z_\mu\|^2+\|Z_{\mu^{-1}}\|^2-2\langle Z_\mu,Z_{\mu^{-1}}\rangle \ \ \ \ \mbox{and} \ \ \ \ \|Z_\mu\|=\|Z_{\mu^{-1}}\|=\|Z\|$$
by dilation invariance. Since $\langle Z_\mu,Z_{\mu^{-1}}\rangle=p\int_{\R^n}\U_\mu^{p-1}Z_\mu Z_{\mu^{-1}}$ and recalling the inequality in \eqref{propbubb}, namely $|Z_\lambda|\le\frac{n-2}{2}\U_\lambda$, we obtain that
\begin{equation}\label{stimaZZ}
|\langle Z_\mu,Z_{\mu^{-1}}\rangle|\le C\int_{\R^n}\U_\mu^p\U_{\mu^{-1}}\,dx .
\end{equation}
{\color{black}Under the Kelvin transform,
\[
\int_{\mathbb R^n\setminus \mathbb{B}_1(0)}\U_\mu^p\U_{\mu^{-1}}
=\int_{\mathbb{B}_1(0)}\U_{\mu^{-1}}^p\U_\mu
\le\int_{\mathbb{B}_1(0)}\U_\mu^p\U_{\mu^{-1}}.
\]
The last inequality follows from $\U_\mu\ge \U_{\mu^{-1}}$ on $\mathbb{B}_1(0)$ and $p>1$. Therefore}
\begin{equation}\label{stimafondamentale}
\int_{\R^n}\U_\mu^p\U_{\mu^{-1}}\,dx = \mathcal O(\mu^{n-2})
\end{equation}
since, in $\mathbb{B}_1(0)$ we have $\U_{\mu^{-1}}\le\gamma_n\mu^{\frac{n-2}{2}}$ and $\int_{\R^n}\U_\mu^p=\mu^{\frac{n-2}{2}}\int_{\R^n}\U^p$.
\item Recalling the definition of $Y_{\mu}$ as in \eqref{Ymu} and the fact that $f'(\mathcal V_\mu)=p\,c_\e^{p-1}\W_\mu^{p-1}$, we can write
\[G_\mu=\underbrace{p\,(c_\e^{p-1}-1)\W_\mu^{p-1}Y_\mu}_{(1)}+ \underbrace{p\big(\W_\mu^{p-1}-\U_\mu^{p-1}\big)Z_\mu}_{(2)}-\underbrace{p\big(\W_\mu^{p-1}-(\U_{\mu^{-1}})^{p-1}\big)Z_{\mu^{-1}}}_{(3)}.\]
Now, using the generalized H\"older's inequality, noting that $\|\W_\mu\|_{L^{2^*}}\le2\|\U\|_{L^{2^*}}$ and $\|Y_\mu\|_{L^{2^*}}\le S^{-\frac12}\|Y_\mu\|\le C$ by Sobolev's inequality and part \ref{prel:b},  we obtain that
\[
\big\|\W_\mu^{p-1}Y_\mu\big\|_{L^s}\le\big\|\W_\mu^{p-1}\big\|_{L^{\frac n2}}\|Y_\mu\|_{L^{2^*}}
=\|\W_\mu\|_{L^{2^*}}^{p-1}\|Y_\mu\|_{L^{2^*}}\le C.
\]
Moreover, since $c_\e=1+\mathcal O(\e)$, we have $|c_\e^{p-1}-1|\le C\e$ and therefore $\|(1)\|_{L^s}\le C\e$. \ \\
As usual, in order to estimate $(2)$ and $(3)$ we can just estimate the $L^{s}$-norm of the term $(2)$ by Kelvin invariance. \ \\
In particular, using again the fact that $|Z_\mu|\le\frac{n-2}{2}\U_\mu$, we can split the integral into two different regions and arguing similarly to the estimate of the error of the local part in \eqref{Rpmu} obtaining that 
\[{\color{black}\|(2)\|_{L^s}^s\le C\int_{\mathbb{B}_1(0)}\big(\U_\mu^{p-1}\U_{\mu^{-1}}\big)^s\,dx=C\,\mathfrak J_\mu \le C\,\eta(\mu)^s.}\]
In conclusion, it is easy to derive that $\|G_\mu\|_{L^s}\le C\big(\e+\eta(\mu)\big)$ and so the claim follows.
\end{enumerate}
\end{proof}
\noindent The next lemma is the core of the linear theory: the operator $\mathcal L_\mu$ is invertible on $K_\mu^\perp$, with a bound on the inverse that does not depend on $\mu$ and $\e$. 

\begin{lemma}\label{lem:linear}
There exist $\mu_0>0$, $\e_0>0$ and $C>0$ such that, for every $\mu\in(0,\mu_0)$ and $\e\in(0,\e_0)$,
\begin{equation}\label{apriori}
\|\mathcal L_\mu(\phi)\|\ge C\|\phi\|\qquad\text{for every }\phi\in K_\mu^\perp .
\end{equation}
Furthermore, the operator $\mathcal L_{\mu}$ is invertible and its inverse is continuous.
\end{lemma}

\begin{proof}
We argue by contradiction. Assume that there exist sequences $\mu_k\to0$, $\e_k\to0$ and $\phi_k\in\DK$ such that
\begin{equation}\label{L1}
\phi_k\in K^\perp_{\mu_k}\qquad\text{and}\qquad\|\phi_k\|=1
\end{equation}
and
\begin{equation}\label{L2}
\mathcal L_{\mu_k}(\phi_k)=h_k,\qquad\text{with }\|h_k\|\to0 .
\end{equation}
In order to simplify the notation, set $\mathcal V_k=\mathcal V_{\mu_k}$, $\W_k=\W_{\mu_k}$, $Y_k=Y_{\mu_k}$, $\U_k=\U_{\mu_k}$, $\tilde \U_k=\U_{\mu_k^{-1}}$, $Z_k=Z_{\mu_k}$, $\tilde Z_k=Z_{\mu_k^{-1}}$. Then
\begin{equation}\label{L3}
\phi_k-i^*\big[f'(\mathcal V_k)\phi_k\big]=h_k+w_k\quad\text{in }\R^n,
\end{equation}
where $w_k=c_kY_k$ for a certain coefficient $c_k\in\R$. \ \\
\medskip
\noindent\emph{Step 1. It holds}
\begin{equation}\label{L6}
\lim_{k}\|w_k\|=0 .
\end{equation}
Indeed, if we test \eqref{L3} with $w_k$, using the definition of $i^{*}$ given in \eqref{i*}, we get
\[
\|w_k\|^2=\langle\phi_k,w_k\rangle-\int_{\R^n}f'(\mathcal V_k)\phi_kw_k-\langle h_k,w_k\rangle .
\]
Moreover, by \eqref{L1}, $\langle\phi_k,w_k\rangle=c_k\langle\phi_k,Y_k\rangle=0$, and, since $h_k\in K^\perp_{\mu_k}$, by \eqref{L2} we obtain that $\langle h_k,w_k\rangle=0$.  \ \\
In addition, using the definition of the function $G_{k}$ in \eqref{Gmu} and \eqref{ortho}, we note that
\[
\int_{\R^n}f'(\mathcal V_k)\phi_kw_k=c_k\int_{\R^n}f'(\mathcal V_k)Y_k\phi_k=c_k\int_{\R^n}G_k\phi_k .
\]
Therefore, by Lemma \ref{lem:prelim}\ref{prel:c}, using also Sobolev's inequality, we obtain that
\[
\|w_k\|^2=|c_k|\Big|\int_{\R^n}G_k\phi_k\Big|\le C |c_{k}| \| G_{k} \|_{s} \| \phi_{k} \|_{2^{*}} \le \bar{C} |c_k|\,\|G_k\|_s\underbrace{\|\phi_k\|}_{=1} =o(1)\,|c_k| .
\]
Finally, since $\|w_k\|=|c_k|\,\|Y_k\|$ and $\|Y_k\|\to\sqrt2\|Z\|>0$ by \ref{prel:b} of Lemma \ref{lem:prelim}, we have that $|c_k|\le C\|w_k\|$; hence 
$$\|w_k\|^2\le o(1)\|w_k\|$$
and so, \eqref{L6} easily follows. \ \\
\medskip
\noindent\emph{Step 2.} Let us consider
\begin{equation}\label{L7}
\tilde\phi_k(y):=\mu_k^{\frac{n-2}{2}}\phi_k(\mu_ky),\qquad y\in\R^n .
\end{equation}
\emph{It holds}
\begin{equation}\label{L8}
\lim_k\tilde\phi_k=0\qquad\text{weakly in }{\mathcal D} .
\end{equation}
First of all, we recall that the norm of ${\mathcal D}$ is invariant under the dilation \eqref{L7} and so we have that $\|\tilde\phi_k\|=1$. Therefore, thanks to the boundedness of the function $\tilde\phi_{k}$, we can say that, up to a subsequence, $\tilde\phi_k\rightharpoonup\tilde\phi_\infty$ weakly in ${\mathcal D}$, strongly in $L^2_{\rm loc}(\R^n)$ and we can also observe that $\tilde\phi_\infty$ is radial. \ \\
Next, let us consider $\psi\in C^\infty_{c}(\R^n)$ and let us define
$$\psi_k(x):=\mu_k^{-\frac{n-2}{2}}\psi\left(\frac{x}{\mu_k}\right),$$ 
so that $\|\psi_k\|=\|\psi\|$. \ \\
Furthermore, testing \eqref{L3} with $\psi_k$ and using the following change of variables $x=\mu_ky$, we obtain
\begin{equation}\label{L9}
\int_{\R^n}\nabla\tilde\phi_k\nabla\psi\,dy-\int_{\R^n}a_k(y)\,\tilde\phi_k\psi\,dy=\langle h_k+w_k,\psi_k\rangle,
\end{equation}
where $a_k(y):=\mu_k^2f'(\mathcal V_k)(\mu_ky)$. \ \\
Moreover, by \eqref{L2} and \eqref{L6}, we can note that
\begin{equation}\label{L10}
|\langle h_k+w_k,\psi_k\rangle|\le\big(\|h_k\|+\|w_k\|\big)\|\psi\|=o(1).
\end{equation}
Now, observing that 
$$\mu_k^2\W^{p-1}_k(\mu_ky)=\big(\mu_k^{\frac{n-2}{2}}\W_k(\mu_ky)\big)^{p-1}$$
\[
\mu_k^{\frac{n-2}{2}}\W_k(\mu_ky)=\U(y)+\mu_k^{\frac{n-2}{2}}\tilde \U_k(\mu_ky),\qquad 0\le\mu_k^{\frac{n-2}{2}}\tilde \U_k(\mu_ky)\le\gamma_n\mu_k^{n-2},
\]
we can conclude that
\begin{equation}\label{L11}
a_k(y)=p\,c_{\e_k}^{p-1}\big(\U(y)+\mathcal O(\mu_k^{n-2})\big)^{p-1}\longrightarrow p\U^{p-1}(y)\qquad\text{uniformly in }\R^n.
\end{equation}
Therefore, by the strong convergence in $L^2(\mathrm{supp}\,\psi)$, we have that
$$\int a_k\tilde\phi_k\psi\to p\int \U^{p-1}\tilde\phi_\infty\psi.$$
So, combining \eqref{L9}, \eqref{L10} and \eqref{L11}, we deduce that $\tilde\phi_\infty\in{\mathcal D}$ is a radial weak solution of
\begin{equation}\label{L12}
-\Delta\tilde\phi_\infty=p\U^{p-1}\tilde\phi_\infty\qquad\text{in }\R^n .
\end{equation}
Moreover, the function $\tilde\phi_\infty$ satisfies the following orthogonality condition
\begin{equation}\label{L13}
\int_{\R^n}\nabla\tilde\phi_\infty\nabla Z\,dy=0 .
\end{equation}
Indeed, since $Z_k(x)=\mu_k^{-\frac{n-2}{2}}Z\left(\frac{x}{\mu_k}\right)$, by dilation invariance, we have that
\[\int_{\R^n}\nabla\tilde\phi_k\nabla Z\,dy=\mu_k^{n}\int_{\R^n}(\nabla\phi_k\cdot\nabla Z_k)(\mu_ky)\,dy=\int_{\R^n}\nabla\phi_k\cdot\nabla Z_k\,dx=\langle\phi_k,Z_k\rangle=0,\]
we can say that \eqref{L13} follows by weak convergence. \ \\
By the well-known nondegeneracy of the solutions of the critical problem in the whole space $\R^{n}$, the only radial solutions of \eqref{L12} in ${\mathcal D}$ are the multiples of $Z$. Hence $\tilde\phi_\infty=aZ$ for some $a\in\R$, and \eqref{L13} forces $a=0$. Thus $\tilde\phi_\infty=0$, independently of the subsequence, and \eqref{L8} easily follows.

\medskip
\noindent\emph{Step 3. A contradiction arises!} First of all we show that
\begin{equation}\label{L14}
\lim_k\int_{\R^n}f'(\mathcal V_k)\phi_k^2=0 .
\end{equation}
Now, using Lemma \ref{lem:sumpower}, it holds that 
\[
\int_{\R^n}f'(\mathcal V_k)\phi_k^2\le C\int_{\R^n}\U_k^{p-1}\phi_k^2+C\int_{\R^n}\tilde \U_k^{p-1}\phi_k^2 .
\]
Since $\mathcal K\U_k=\tilde \U_k$ and $\mathcal K\phi_k=\phi_k$, we have 
$$\tilde \U_k^{p-1}(x)=|x|^{-4}\U_k^{p-1}(x^*) \ \ \ \mbox{and} \ \ \ \phi^{2}_k(x)=|x|^{4-2n}\phi^{2}_k(x^*),$$
with $x^*=\frac{x}{|x|^2}$. Hence the change of variables $x=z^*$, $dx=|z|^{-2n}dz$, shows that the two integrals on the right-hand side coincide. Moreover, the change of variables $x=\mu_ky$ gives
\[
\int_{\R^n}\U_k^{p-1}\phi_k^2\,dx=\int_{\R^n}\U^{p-1}\tilde\phi_k^2\,dy .
\]
By Lemma \ref{lem:compact} and \eqref{L8} we can conclude that $\int_{\R^n}\U^{p-1}\tilde\phi_k^2\to0$ and so \eqref{L14} follows. \ \\
On the other hand, testing \eqref{L3} with $\phi_k$ we deduce that
\begin{equation}\label{L15}
\int_{\R^n}|\nabla\phi_k|^2=\int_{\R^n}f'(\mathcal V_k)\phi_k^2+\int_{\R^n}\big(\nabla h_k+\nabla w_k\big)\nabla\phi_k .
\end{equation}
Therefore, from \eqref{L2}, \eqref{L6} and \eqref{L14} it follows that $\lim_k\|\phi_k\|=0$, which contradicts \eqref{L1}. \ \\ \\
\medskip
\noindent\emph{Step 4. $\mathcal L_\mu$ is invertible on $K_\mu^\perp$ and its inverse is continuous.}
For $\phi\in K_\mu^\perp$ we have $\Pi_\mu^\perp\phi=\phi$, so that
\[
\mathcal L_\mu=\mathrm{Id}-\mathcal T_\mu\quad\text{on }K_\mu^\perp,\qquad\text{where}\qquad \mathcal T_\mu(\phi):=\Pi_\mu^\perp i^*\big[f'(\mathcal V_\mu)\phi\big].
\]
We claim that $\mathcal T_\mu$ is a compact operator on $K_\mu^\perp$. Recall that $i^*:L^s(\R^n)\to{\mathcal D}$ is not compact; compactness comes from the weight $f'(\mathcal V_\mu)$. Since $i^*$ and $\Pi_\mu^\perp$ are continuous, it is enough to show that 
$$\phi_m\rightharpoonup0 \ \ \mbox{weakly in} \ \ \ \DK \ \ \ \mbox{implies} \ \ \ f'(\mathcal V_\mu)\phi_m\to0 \ \ \mbox{in} \ \ L^s(\R^n).$$
Moreover, for fixed $\mu$, the function $f'(\mathcal V_\mu)$ is bounded and 
$$f'(\mathcal V_\mu)\le C_\mu(1+|x|)^{-4}, \ \ \ \mbox{so that} \ \ \  f'(\mathcal V_\mu)\in L^{\frac n2}(\R^n).$$ 
Now, let us consider $R>0$. Therefore, by H\"older's inequality, we have that
\[
\|f'(\mathcal V_\mu)\phi_m\|_{L^s(\R^n\setminus \mathbb{B}_R(0))}\le\|f'(\mathcal V_\mu)\|_{L^{\frac n2}(\R^n\setminus \mathbb{B}_{R}(0))}\|\phi_m\|_{L^{2^*}},
\]
which is small for $R$ large, uniformly in $m$. On the other hand, 
$$\|f'(\mathcal V_\mu)\phi_m\|_{L^s(B_R)}\le C_\mu\|\phi_m\|_{L^s(B_R)}\to0$$ 
by Rellich's theorem, since $s<2^*$. This proves the claim. \ \\
Finally, $\mathcal L_\mu=\mathrm{Id}-\mathcal T_\mu$ with $\mathcal T_\mu$ compact on $K_\mu^\perp$. So, by \eqref{apriori}, $\mathcal L_\mu$ is injective. Therefore, by Fredholm's alternative theorem, $\mathcal L_\mu$ is also surjective, hence invertible. Finally, \eqref{apriori} gives ${\color{black}\|\mathcal L_\mu^{-1}\|_{\mathcal L(K_\mu^\perp,K_\mu^\perp)}}\le C^{-1}$, with $C$ independent of $\mu\in(0,\mu_0)$ and $\e\in(0,\e_0)$.
\end{proof}

\ \\
\section{The projected problem}\label{sec:projected}
\noindent In this section we solve \eqref{1eq} for every $2<\a<n$. For $\phi\in K_\mu^\perp$ we have $\Pi_\mu^\perp\phi=\phi$; since $\Pi_\mu^\perp$ is idempotent, $\Pi^\perp_\mu\big[\phi-i^*(f'(\mathcal V_\mu)\phi)\big]$ is exactly the operator $\mathcal L_\mu$ of Lemma \ref{lem:linear}. Hence \eqref{1eq} is equivalent to the fixed point problem
\begin{equation}\label{fixed}
\phi=T_\mu(\phi):=\mathcal L_\mu^{-1}\Pi_\mu^\perp i^*\big[S_\e(\mathcal V_\mu)+Q(\phi)-\e\big(\mathcal N(\mathcal V_\mu+\phi)-\mathcal N(\mathcal V_\mu)\big)\big],\qquad \phi\in K_\mu^\perp,
\end{equation}
where $Q(\phi):=f(\mathcal V_\mu+\phi)-f(\mathcal V_\mu)-f'(\mathcal V_\mu)\phi$ and we used $\mathcal E_\mu=i^*\big(S_\e(\mathcal V_\mu)\big)$. \ \\
\noindent We solve \eqref{fixed} by a contraction argument in the Dirichlet norm, on a set of functions defined by two conditions: a bound on $\|\phi\|$ and a pointwise bound on $\phi$ relative to $\W_\mu$. To show that $T_\mu$ preserves the second condition, we need a pointwise estimate for the solutions of the linear problem. We prove it directly for a tower with a finite number of bubbles, since the argument is the same.

\subsection{A pointwise estimate from the energy}\label{sub:pointwise}
Let $\ell\ge2$ be an integer and let $\theta\in\left(0,\frac14\right)$. In this subsection we consider
\begin{equation}\label{gentower}
\W:=\sum_{i=1}^\ell\U_{\lambda_i},\qquad 0<\lambda_1<\dots<\lambda_\ell,\qquad \lambda_{\ell+1-i}=\lambda_i^{-1},\qquad \frac\theta2\le\frac{\lambda_i}{\lambda_{i+1}}\le2\theta\quad(1\le i<\ell).
\end{equation}
For $\ell=2$, $\lambda_1=\mu$ and $\theta=\mu^2$ this is the function $\W_\mu$ defined in \eqref{W}. \ \\
Moreover, for a function $\phi$ we set
\begin{equation}\label{normepesate}
\|\phi\|_*:=\Big\|\frac{\phi}{\W}\Big\|_{L^\infty(\R^n)} .
\end{equation}
Notice that $\W\in\DK$ and, if $\phi\in\DK$, we can observe that $\frac{\phi}{\W}$ is invariant under $x\mapsto x^*$.

\begin{lemma}\label{lem:post}
Let $\ell\ge2$ and let $\W$ be as in \eqref{gentower}. There exists $C>0$, which depends only on $n$ and $\ell$, such that the following holds for every $\theta\in\left(0,\frac14\right)$ and for every $\e$ small. Let $\psi\in\DK$ be a weak solution of
\[
-\Delta\psi-f'(c_\e\W)\psi=H\qquad\text{in}\ \ \R^n,\qquad\text{with}\qquad |H|\le M\,\W^p\quad\text{in }\{|x|\le2\lambda_1\},
\]
for some $M\ge0$. Then
\begin{equation}\label{post}
\|\psi\|_*\le C\Big(\theta^{-\frac{n-2}{4}}\|\psi\|+\theta M\Big).
\end{equation}
\end{lemma}
\begin{proof}
Since $\frac{\psi}{\W}$ is invariant under $x\mapsto x^*$, it is enough to estimate it in $\mathbb B_1(0)$. We will use that, for every $\lambda>0$,
\begin{equation}\label{lowerU}
\U_\lambda(x)\ge\gamma_n2^{-\frac{n-2}{2}}\min\left\{\lambda^{-\frac{n-2}{2}},\ \lambda^{\frac{n-2}{2}}|x|^{2-n}\right\}.
\end{equation}
We will split the ball $\mathbb{B}_{1}(0)$ into two different regions, as follows. \ \\ \\
\emph{First region: $\lambda_1\le|x|\le1$.} For the radial function $\psi\in\DK$ we have the classical radial lemma (see for instance \cite{Str,Ni}) which gives us
\[
|\psi(x)|\le C|x|^{-\frac{n-2}{2}}\|\psi\| .
\]
Indeed, for every radial $\psi\in C^\infty_c$,
$$|\psi(r)|\le\int_r^\infty|\psi'(t)|dt\le\left(\int_r^\infty|\psi'|^2t^{n-1}dt\right)^{\frac12}\left(\int_r^\infty t^{1-n}dt\right)^{\frac12}.$$
Since $\lambda_\ell\ge1$, there is $i\in\{1,\dots,\ell-1\}$ such that $\lambda_i\le|x|\le\lambda_{i+1}$. Let $d_i:=\sqrt{\lambda_i\lambda_{i+1}}$. \ \\
In particular, if $\lambda_i\le|x|\le d_i$, we use $\W\ge\U_{\lambda_i}$, while if $d_i\le|x|\le\lambda_{i+1}$ we use $\W\ge\U_{\lambda_{i+1}}$. By \eqref{lowerU}, in the two cases we get, respectively,
\[\frac{|\psi(x)|}{\W(x)}\le C\left(\frac{|x|}{\lambda_i}\right)^{\frac{n-2}{2}}\|\psi\|\qquad\text{and}\qquad \frac{|\psi(x)|}{\W(x)}\le C\left(\frac{\lambda_{i+1}}{|x|}\right)^{\frac{n-2}{2}}\|\psi\|\]
and in both cases the right-hand side is at most
\[C\left(\frac{\lambda_{i+1}}{\lambda_i}\right)^{\frac{n-2}{4}}\|\psi\|\le C\,\theta^{-\frac{n-2}{4}}\|\psi\|.\] \ \\ \\
\emph{Second region: $|x|\le\lambda_1$.} Let 
$$v(y)=\lambda_1^{\frac{n-2}{2}}\psi(\lambda_1y) \qquad \mbox{and} \qquad \tilde\W(y)=\lambda_1^{\frac{n-2}{2}}\W(\lambda_1y).$$
Moreover, since 
$$\lambda_1^{\frac{n-2}{2}}\U_{\lambda_i}(\lambda_1y)\le\gamma_n\left(\frac{\lambda_1}{\lambda_i}\right)^{\frac{n-2}{2}},$$
we have $\U\le\tilde\W\le C$ in $\R^n$. Then $-\Delta v=\tilde a\,v+\tilde H$ in $\mathbb B_2(0)$, with
\[
0\le\tilde a(y)=p\,c_\e^{p-1}\tilde\W^{p-1}(y)\le C \qquad \mbox{and} \qquad |\tilde H(y)|=\lambda_1^{\frac{n+2}{2}}|H(\lambda_1y)|\le M\tilde\W^p(y)\le CM .
\]
Now, let us consider $|y|\le1$. Therefore, since $\sqrt\theta<1$, the ball $\mathbb B_{\sqrt\theta}(y)$ is contained in $\mathbb B_2(0)$ and \cite[Theorem 8.17]{GT}, applied in this ball, gives
\begin{equation}\label{smallball}
|v(y)|\le C\Big((\sqrt\theta)^{-\frac{n-2}{2}}\|v\|_{L^{2^*}(\mathbb B_{\sqrt\theta}(y))}+(\sqrt\theta)^2\|\tilde H\|_{L^\infty(\mathbb B_2(0))}\Big)\le C\Big(\theta^{-\frac{n-2}{4}}\|\psi\|+\theta M\Big),
\end{equation}
because 
$$\|v\|_{2^*}=\|\psi\|_{2^*}\le C\|\psi\|.$$
Finally, since $\tilde\W\ge\U\ge c>0$ in $\mathbb B_1(0)$, we get
$$\sup_{|x|\le\lambda_1}\frac{|\psi|}{\W}\le C\Big(\theta^{-\frac{n-2}{4}}\|\psi\|+\theta M\Big)$$
and the claim follows.
\end{proof}

\begin{remark}\label{rem:smallball}
The choice of balls of radius $\sqrt\theta$ in \eqref{smallball} is the key point. In the rescaled variable $y$ the right-hand side is only bounded, so that on balls of radius $1$ it would give a contribution of order $1$. On balls of radius $\sqrt\theta$ this contribution is of order $\theta$, while the energy term loses the factor $\theta^{-\frac{n-2}{4}}$, which is the same loss that we have between two consecutive scales.
\end{remark}

\subsection{Pointwise estimates of the nonlinear terms}

\begin{lemma}\label{lem:Npoint}
There exists $C>0$ such that, for $\e$ small and for every $\phi,\phi_1,\phi_2 \,\in\mathcal D$ such that, with $\W=\W_\mu$ in \eqref{normepesate}, $\|\phi\|_*,\|\phi_1\|_*,\|\phi_2\|_*\le\delta\le\frac12$, we have $\frac12\mathcal V_\mu\le \mathcal V_{\mu}+\phi\le\frac32\mathcal V_{\mu}$ and the following estimates hold.
\begin{enumerate}
\item[(i)] Pointwise bounds for $Q$:
\begin{equation}\label{Qpt}
|Q(\phi)|\le C\,\W_{\mu}^{p-2}\phi^2\le C\delta\,\W_{\mu}^{p-1}|\phi|,
\end{equation}
\begin{equation}\label{Qlip}
|Q(\phi_1)-Q(\phi_2)|\le C\delta\,\W_{\mu}^{p-1}|\phi_1-\phi_2|.
\end{equation}
\item[(ii)] Pointwise Lipschitz bound for $\mathcal N$:
\begin{equation}\label{Nlip}
|\mathcal N(\mathcal V_{\mu}+\phi_1)-\mathcal N(\mathcal V_{\mu}+\phi_2)|\le C\Big[\big(I_\a*(\W_{\mu}^{q-1}|\phi_1-\phi_2|)\big)\W_{\mu}^{q-1}+\W_{\mu}^{p-1}|\phi_1-\phi_2|\Big].
\end{equation}
\item[(iii)] Pointwise bounds relative to $\W_\mu^p$:
\begin{equation}\label{Qstar}
|Q(\phi)|\le C\delta^2\,\W_\mu^p,\qquad |\mathcal N(\mathcal V_{\mu}+\phi)-\mathcal N(\mathcal V_{\mu})|\le C\delta\,\W_\mu^p .
\end{equation}
\item[(iv)] Energy bounds:
\begin{equation}\label{NQs}
\|Q(\phi_1)-Q(\phi_2)\|_s\le C\delta\|\phi_1-\phi_2\|,\qquad \|\mathcal N(\mathcal V_{\mu}+\phi_1)-\mathcal N(\mathcal V_{\mu}+\phi_2)\|_s\le C\|\phi_1-\phi_2\|.
\end{equation}
In particular, for $\phi_2=0$, $\|Q(\phi)\|_s\le C\delta\|\phi\|$.
\end{enumerate}
\end{lemma}
\begin{proof}
Since $c_\e\ge1$, $|\phi|\le\delta \W_{\mu} \le\frac12\mathcal V_{\mu}$. All the functions $\mathcal V_{\mu}+\phi$, $\mathcal V_{\mu}+\phi_i$ and their convex combinations take values in $\left[\frac12\mathcal V_{\mu},\frac32\mathcal V_{\mu}\right]$, where, for every $t\in\R$, $\xi^t\le C_t\mathcal V_{\mu}^t$. \ \\ \\
\emph{Proof of (i).} The mean value theorem gives \eqref{Qpt} and \eqref{Qlip}. In particular, for \eqref{Qlip}, we write
$$Q(\phi_1)-Q(\phi_2)=\int_0^1\big[f'(\mathcal V_{\mu}+\phi_2+\tau(\phi_1-\phi_2))-f'(\mathcal V_{\mu})\big]d\tau\,(\phi_1-\phi_2)$$
and we use
$$|f'(\mathcal V_{\mu}+\varphi)-f'(\mathcal V_{\mu})|\le C\mathcal V_{\mu}^{p-2}|\varphi|\le C\delta \W_{\mu}^{p-1}.$$ \ \\
\emph{Proof of (ii).} Letting $u_i=\mathcal V_{\mu}+\phi_i$, we can write
\[
\mathcal N(u_1)-\mathcal N(u_2)=\big(I_\a*[u_1^q-u_2^q]\big)u_1^{q-1}+\big(I_\a*u_2^q\big)\big[u_1^{q-1}-u_2^{q-1}\big],
\]
with $|u_1^q-u_2^q|\le C\W_{\mu}^{q-1}|\phi_1-\phi_2|$ and
$$u_1^{q-1}\le C\W_{\mu}^{q-1}, \ \ \ |u_1^{q-1}-u_2^{q-1}|\le C\W_{\mu}^{q-2}|\phi_1-\phi_2|.$$
Moreover, by Lemma \ref{lem:sumpower} and Lemma \ref{lem:key}, we know that
\begin{equation}\label{IWq}
I_\a*u_2^q\le C\,I_\a*\W_{\mu}^q\le C\,I_\a*\big(\U_\mu^q+\U_{\mu^{-1}}^q\big)\le C\,\W_{\mu}^{r_\a},
\end{equation}
and, using that $r_\a+q-2=p-1$, \eqref{Nlip} easily follows. \ \\ \\
\emph{Proof of (iii).} We use $|\phi|\le\delta\W_\mu$ in \eqref{Qpt} and in \eqref{Nlip} with $\phi_1=\phi$ and $\phi_2=0$, together with \eqref{IWq} and $r_\a+q-1=p$. \ \\ \\
\emph{Proof of (iv).} By \eqref{Qlip} and H\"older's inequality, 
$$\|Q(\phi_1)-Q(\phi_2)\|_s\le C\delta\|\W_\mu^{p-1}(\phi_1-\phi_2)\|_s\le C\delta\|\W_\mu\|_{2^*}^{p-1}\|\phi_1-\phi_2\|_{2^*}\le C\delta\|\phi_1-\phi_2\|.$$
Similarly, by \eqref{Nlip}, H\"older's inequality and \eqref{HLS},
\[
\|\mathcal N(\mathcal V_{\mu}+\phi_1)-\mathcal N(\mathcal V_{\mu}+\phi_2)\|_s\le C\big(\|\W_\mu^{q-1}(\phi_1-\phi_2)\|_{s_\a}\|\W_\mu\|_{2^*}^{q-1}+\|\W_\mu\|_{2^*}^{p-1}\|\phi_1-\phi_2\|_{2^*}\big)\le C\|\phi_1-\phi_2\|,
\]
since $\|\W_\mu^{q-1}(\phi_1-\phi_2)\|_{s_\a}\le\|\W_\mu\|_{2^*}^{q-1}\|\phi_1-\phi_2\|_{2^*}$ and $\|\W_\mu\|_{2^*}\le2\|\U\|_{2^*}$.
\end{proof}

\subsection{Solution of the projected problem}

\begin{proposition}\label{prop:phi}
Let $n\ge3$, $2<\a<n$ and $C_0>0$. There exist $\delta\in \left(0,\frac12\right]$, $\Lambda,\mu_0,\e_0>0$ such that, for every $\mu\in(0,\mu_0)$ and $\e\in(0,\e_0)$ with $\e\le C_0\mu^{\a-2}$, equation \eqref{1eq} has a unique solution $\phi_\mu$ in
\[
\mathcal B_\mu:=\big\{\phi\in K_\mu^\perp:\ \|\phi\|\le\Lambda\eta(\mu),\ |\phi|\le\delta\W_\mu\ \quad \text{a.e. in} \quad \R^n\big\}.
\]
In particular
\begin{equation}\label{phiest}
\|\phi_\mu\|\le\Lambda\eta(\mu),\qquad |\phi_\mu|\le\delta \W_\mu\le\tfrac12\mathcal V_\mu\quad\text{in }\R^n
\end{equation}
and, more precisely,
\begin{equation}\label{phistar}
\Big\|\frac{\phi_\mu}{\W_\mu}\Big\|_{L^\infty(\R^n)}\le C\mu^{-\frac{n-2}{2}}\eta(\mu)\longrightarrow0\qquad\text{as }\mu\to0 .
\end{equation}
Moreover, for fixed $\e$, the map $\mu\mapsto\phi_\mu$ is continuous in $\mathcal D$ on its admissible interval.
\end{proposition}
\begin{proof}
For $\phi\in\mathcal B_\mu$ we set
\[
h(\phi):=S_\e(\mathcal V_{\mu})+Q(\phi)-\e\big[\mathcal N(\mathcal V_{\mu}+\phi)-\mathcal N(\mathcal V_{\mu})\big],
\]
so that $T_\mu(\phi)=\mathcal L_\mu^{-1}\Pi^\perp_\mu i^*h(\phi)$. In particular, the function $h(\phi)$ is radial and $\mathcal K^\sharp h(\phi)=h(\phi)$. \ \\
Moreover we have that
\begin{equation}\label{hbound}
|h(\phi)|\le C\,\W_\mu^p\qquad\text{in }\R^n.
\end{equation}
Indeed, by \eqref{elem2} and \eqref{IWq}, it holds that $|S_\e(\mathcal V_{\mu})|\le C\W_{\mu}^p$ and the other terms are controlled by Lemma \ref{lem:Npoint}. \ \\
In particular $h(\phi)\in L^s(\R^n)$ and, by Lemma \ref{lem:linear}, we know that the quantity $\psi:=T_\mu(\phi)\in K_\mu^\perp$ is well defined. \ \\
Furthermore, by the definition of $\Pi_\mu^\perp$, there exists $\lambda\in\R$ such that
\begin{equation}\label{psieq}
-\Delta\psi-f'(\mathcal V_{\mu})\psi=h(\phi)+\lambda(-\Delta Y_\mu) .
\end{equation}
Now, testing \eqref{psieq} with $Y_\mu$ and using $\langle\psi,Y_\mu\rangle=0$, we have
\[
\lambda\|Y_\mu\|^2=-\int_{\R^n}f'(\mathcal V_\mu)\psi\,Y_\mu\,dx-\int_{\R^n}h(\phi)Y_\mu\,dx ;
\]
so, by H\"older's inequality and by \ref{prel:b} of Lemma \ref{lem:prelim}, it holds that
\begin{equation}\label{lambdabound}
|\lambda|\le C\big(\|\psi\|+\|h(\phi)\|_s\big).
\end{equation}
We denote by $C$ constants depending only on $n$, $\a$ and $C_0$, and not on $\delta$, $\Lambda$, $\mu$, $\e$. \ \\ \\
\emph{Step 1: $\mathcal B_\mu$ is closed in $\mathcal D$.} Let $\{\phi_j\}_{j \in J} \subset\mathcal B_\mu$ with $\phi_j\to\phi$ in $\mathcal D$. Then $\phi\in K_\mu^\perp$ and $\|\phi\|\le\Lambda\eta(\mu)$. Moreover, up to a subsequence, $\phi_j\to\phi$ a.e. in $\R^n$, so that $|\phi|\le\delta\W_\mu$ a.e. in $\R^n$. Hence $\mathcal B_\mu$, with the distance induced by $\|\cdot\|$, is a complete metric space. \ \\ \\
\emph{Step 2: contraction in the Dirichlet norm.} Let us consider $\phi_1,\phi_2\in\mathcal B_\mu$. Then
$$h(\phi_1)-h(\phi_2)=Q(\phi_1)-Q(\phi_2)-\e\big[\mathcal N(\mathcal V_{\mu}+\phi_1)-\mathcal N(\mathcal V_{\mu}+\phi_2)\big]$$
and, by Lemma \ref{lem:linear} and \eqref{NQs},
\[
\|T_\mu(\phi_1)-T_\mu(\phi_2)\|\le C\|h(\phi_1)-h(\phi_2)\|_s\le C_1(\delta+\e)\|\phi_1-\phi_2\| .
\]
We fix $\delta\in\left(0,\frac12\right]$ so small that $C_1\delta\le\frac14$. For $\e\le\frac1{4C_1}$ we have that \emph{for every $2<\a<n$}, $T_\mu$ is a contraction on $\mathcal B_\mu$, with constant $\frac12$, with respect to the Dirichlet norm. \ \\ \\
\emph{Step 3: $T_\mu(\mathcal B_\mu)\subset\mathcal B_\mu$, the energy part.} By Lemma \ref{lem:linear}, the proof of Proposition \ref{prop:error} and Lemma \ref{lem:Npoint}, possibly enlarging $C_1$ and decreasing $\delta$ accordingly,
\[
\|\psi\|\le C_1\big(\|S_\e(\mathcal V_{\mu})\|_s+\|Q(\phi)\|_s+\e\|\mathcal N(\mathcal V_{\mu}+\phi)-\mathcal N(\mathcal V_{\mu})\|_s\big)\le C_1\big(\eta+(\delta+\e)\Lambda\eta\big).
\]
We choose $\Lambda:=4C_1$. Since $C_1\delta\le\frac14$ and $C_1\e\le\frac14$ for $\e$ small, we get $\|\psi\|\le\Lambda\eta$. \ \\ \\
\emph{Step 4: $T_\mu(\mathcal B_\mu)\subset\mathcal B_\mu$, pointwise part.} By Step 3, \eqref{hbound}, \eqref{lambdabound} and 
$$|\Delta Y_\mu|\le C(\U_\mu^p+\U_{\mu^{-1}}^p)\le C\W_\mu^p,$$
the right-hand side of \eqref{psieq} is bounded by $C\W_\mu^p$ for $\mu$ small. Hence we can apply Lemma \ref{lem:post} with $\ell=2$, $\lambda_1=\mu$ and $\theta=\mu^2$ and we obtain that
\begin{equation}\label{psistar}
\Big\|\frac{\psi}{\W_\mu}\Big\|_{L^\infty(\R^n)}\le C\big(\mu^{-\frac{n-2}{2}}\|\psi\|+\mu^2\big)\le C\big(\Lambda\,\mu^{-\frac{n-2}{2}}\eta(\mu)+\mu^2\big)\le C\,(\Lambda+1)\,\mu^{-\frac{n-2}{2}}\eta(\mu),
\end{equation}
where in the last inequality we used that $\mu^2\le C\mu^{-\frac{n-2}{2}}\eta(\mu)$ by \eqref{eta}. \ \\
Indeed,
\[
\mu^{-\frac{n-2}{2}}\eta(\mu)=
\begin{cases}
\mu^{\frac{n-2}{2}} & 3\le n\le5,\\[2pt]
\mu^{2}|\log\mu|^{\frac23} & n=6,\\[2pt]
\mu^{2} & n\ge7 .
\end{cases}
\]
In particular it tends to $0$ as $\mu\to0$ and, since $\delta$ and $\Lambda$ are fixed, we have $|\psi|\le\delta\W_\mu$ for $\mu$ small. \ \\ \\
\emph{Step 5: conclusion.} By \emph{Steps 1-4} and the contraction mapping principle in $\mathcal B_\mu$ with the Dirichlet norm, we get that $T_\mu$ has a unique fixed point $\phi_\mu\in\mathcal B_\mu$, which satisfies \eqref{phiest}. Moreover, since $\phi_\mu=T_\mu(\phi_\mu)$, \eqref{phistar} is \eqref{psistar} with $\psi=\phi_\mu$. \ \\ \\
\emph{Step 6: continuity.} Now, we let $\mu_j\to\mu_\star\in(0,\mu_0)$, with $\e$ fixed and, for simplicity, we set $\phi_j:=\phi_{\mu_j}$, $\mathcal V_j:=\mathcal V_{\mu_j}$, $Y_j:=Y_{\mu_j}$. Since $\mu_j$ stays in a compact subset of $(0,\mu_0)$, there is $C_\star>0$ such that 
$$\W_{\mu_j}\le C_\star\,\omega \qquad \mbox{in} \qquad \R^n, \qquad \mbox{with} \qquad \omega(x):=(1+|x|^2)^{-\frac{n-2}{2}}\in L^{2^*}(\R^n).$$
Moreover, by \eqref{phiest}, $\{\phi_j\}_{j \in J}$ is bounded in $\mathcal D$ and $|\phi_j|\le\delta C_\star\omega$. Hence, up to a subsequence, $\phi_j\rightharpoonup\phi$ in $\mathcal D$ and $\phi_j\to\phi$ a.e., so that $\phi_j\to\phi$ in $L^{2^*}(\R^n)$ by dominated convergence and $|\phi|\le\delta \W_{\mu_\star}$.\ \\
Furthermore, by \eqref{psieq}, each $\phi_j$ satisfies
\[
\phi_j=i^*\big[f'(\mathcal V_j)\phi_j+h_j(\phi_j)\big]+\lambda_jY_j,
\]
where $h_j$ is $h$ with $\mu=\mu_j$, and \eqref{lambdabound} gives $|\lambda_j|\le C$.\ \\
Furthermore, by \eqref{Qpt}, \eqref{Nlip} and \eqref{IWq}, all the terms in the square bracket are bounded by $C\omega^p\in L^s(\R^n)$, and they converge a.e. (for the nonlocal terms, by dominated convergence in the convolution). Hence 
$$f'(\mathcal V_j)\phi_j+h_j(\phi_j)\to f'(\mathcal V_{\mu_\star})\phi+h_\star(\phi) \in L^s(\R^n).$$
Moreover $Y_j\to Y_{\mu_\star}$ in $\mathcal D$ and, up to a subsequence, $\lambda_j\to\lambda_\star$. Since $i^*:L^s\to\mathcal D$ is continuous, $\phi_j\to\phi$ strongly in $\mathcal D$, and
\[
\phi=i^*\big[f'(\mathcal V_{\mu_\star})\phi+h_\star(\phi)\big]+\lambda_\star Y_{\mu_\star},\qquad \langle\phi,Y_{\mu_\star}\rangle=\lim_j\langle\phi_j,Y_j\rangle=0 .
\]
Thus $\phi\in K_{\mu_\star}^\perp$ solves \eqref{1eq} with $\mu=\mu_\star$. Moreover $\|\phi\|\le\Lambda\eta(\mu_\star)$ and $\|\phi\|_*\le\delta$, that is $\phi\in\mathcal B_{\mu_\star}$, and by uniqueness $\phi=\phi_{\mu_\star}$. Since the limit does not depend on the subsequence, $\phi_{\mu_j}\to\phi_{\mu_\star}$ in $\mathcal D$. In particular, the function $F$ defined in \eqref{redeq} below is continuous.
\end{proof}

\begin{remark}\label{rem:roles}
In the proof above no Lipschitz property of $t\mapsto t^{q-1}$ near $t=0$ is used, because $\mathcal V_\mu+\phi$ never leaves $\left[\frac12\mathcal V_\mu,\frac32\mathcal V_\mu\right]$. Indeed, the pointwise condition gives
\[
\big(I_\a*(\mathcal V_\mu+\phi)^q\big)(\mathcal V_\mu+\phi)^{q-2}\le C\,(I_\a*\W_\mu^q)\,\W_\mu^{q-2}\le C\,\W_\mu^{p-1}
\]
also when $q-2<0$, and this is what we need for the contraction in the Dirichlet norm (see Step 2). \ \\
Conversely, the smallness $\|\phi\|=\mathcal O(\eta)$, through Lemma \ref{lem:post}, gives the pointwise constraint (see Step 4). \ \\
Moreover, we point out that the pointwise smallness cannot be read directly from the size of the error relative to $\W_\mu^p$. Indeed, near $|x|=1$ the two bubbles coincide: if $\U_\mu=\U_{\mu^{-1}}=u$, then
\[
\frac{R_p(\mu)}{\W_\mu^p}=\frac{(2u)^p-2u^p}{(2u)^p}=1-2^{1-p},
\]
so that the error is of the same order as $\W_\mu^p$ there. Nevertheless, by \eqref{phistar}, $\frac{\phi_\mu}{\W_\mu}$ tends to zero uniformly, also near $|x|=1$. Finally, as a consequence, one has that $u_\e=\mathcal V_\mu+\phi_\mu\ge\frac12\mathcal V_\mu>0$.
\end{remark}

\section{The reduced equation: choice of the parameter}\label{sec:reduced}

\subsection{The reduced equation}\label{sub:redeq}
Let $\phi=\phi_\mu\in K_\mu^\perp$ solve \eqref{1eq} and set $u_\e:=\mathcal V_\mu+\phi_\mu$. Then there exists $\mathfrak c= \mathfrak c(\mu,\varepsilon)\in\mathbb R$ such that
\begin{equation}\label{c}
-\Delta u_\varepsilon-f(u_\varepsilon)+\varepsilon\mathcal N(u_\varepsilon)=\mathfrak c\,(-\Delta Y_\mu)=\mathfrak c\,p\big(\U_\mu^{p-1}Z_\mu-\U_{\mu^{-1}}^{p-1}Z_{\mu^{-1}}\big).
\end{equation}
Testing \eqref{c} with $Y_\mu$ and using \eqref{kelvinproj} gives
\[\mathfrak c\,\|Y_\mu\|^2=-\int_{\mathbb R^n}S_\varepsilon(u_\varepsilon)\,Y_\mu\,dx=-2\int_{\mathbb R^n}S_\varepsilon(u_\varepsilon)\,Z_\mu\,dx.\]
Hence \eqref{2eq} holds if and only if
\begin{equation}\label{redeq}
F(\mu):=\int_{\mathbb R^n}S_\varepsilon(\mathcal V_\mu+\phi_\mu)\,Z_\mu\,dx=0 ,
\end{equation}
which is a single scalar equation in $\mu$. \ \\
Therefore, in the following we want to solve \eqref{redeq}. In particular, we fix
\begin{equation}\label{C0choice}
C_0:=2^{\a-1}\frac{A_n}{B_{n,\a}},
\end{equation}
where $A_n,B_{n,\a}>0$ are the constants defined in \eqref{Andef} and \eqref{Bdef} below, and we take $\mu_0,\e_0$ as in Proposition \ref{prop:phi} with this constant $C_0$. \ \\
Throughout the section $\mu\in(0,\mu_0)$, $\e\in(0,\e_0)$ and $\e\le C_0\mu^{\a-2}$. Let $\phi_\mu$ be given by Proposition \ref{prop:phi} and $\mathcal V_\mu=c_\e \W_\mu$. We split
\begin{equation}\label{Fsplit}
F(\mu)=\int_{\R^n}S_\e(\mathcal V_\mu)Z_\mu\,dx+\Theta(\mu),\qquad
\Theta(\mu):=\int_{\R^n}\big[S_\e(\mathcal V_\mu+\phi_\mu)-S_\e(\mathcal V_\mu)\big]Z_\mu\,dx .
\end{equation}
The first term contains the information on $\mu$ which will be studied in Subsection \ref{sub:loc} and in Subsection \ref{sub:nl}; instead $\Theta$ is a remainder term, which will be estimated in Subsection \ref{sub:rem}. Finally, the reduced equation is solved in Subsection \ref{sub:two-proof}.

\noindent\emph{The projection of $S_\e(\mathcal V_\mu)$.} By \eqref{NU} and \eqref{SV}, we know that
$$R_{\mathcal N}(\mu)=\mathcal N(\W_\mu)-\kappa_{n,\a}\big(\U_\mu^p+\U_{\mu^{-1}}^p\big).$$
Moreover $\int_{\R^n}\U_\mu^pZ_\mu=0$, because $\int_{\R^n}\U_\lambda^{p+1}$ does not depend on $\lambda$, and, by $|Z_\mu|\le\frac{n-2}{2}\U_\mu$, \eqref{kelvinsplit} and \eqref{stimafondamentale} we know also that
$$\left|\int_{\R^n}\U_{\mu^{-1}}^pZ_\mu\right|\le C\int_{\R^n}\U_\mu^p\U_{\mu^{-1}}=\mathcal O(\mu^{n-2}).$$
Hence
\begin{equation}\label{r:split}
\int_{\R^n}S_\e(\mathcal V_\mu)Z_\mu\,dx=c_\e^pP_{\rm loc}(\mu)-\e c_\e^{2q-1}P_{\rm nl}(\mu)+\mathcal O\big(\e\mu^{n-2}\big),
\end{equation}
where
\[
P_{\rm loc}(\mu):=\int_{\R^n}R_p(\mu)Z_\mu\,dx,\qquad P_{\rm nl}(\mu):=\int_{\R^n}\mathcal N(\W_\mu)Z_\mu\,dx
\]
are the projections of the local and of the nonlocal interaction between the two bubbles. They are computed in Subsections \ref{sub:loc} and \ref{sub:nl}.

\subsection{Projection of the local interaction}\label{sub:loc} \ \\ \\
\noindent\emph{Elementary estimates.} As in Section \ref{sec:error}, we split $\R^n$ into $\mathbb B_1(0)$ and its complement (Remark \ref{rem:regions}). Besides \eqref{kelvinsplit} and \eqref{stimafondamentale}, we need
\begin{equation}\label{r:basic}
\int_{\mathbb B_1(0)}\U_{\mu^{-1}}^p\U_\mu\,dx=\mathcal O(\mu^n),\qquad
\int_{\mathbb B_1(0)}\U_\mu^{p-1}\U_{\mu^{-1}}^2\,dx=o(\mu^{n-2}),
\end{equation}
which follow from 
$$\U_{\mu^{-1}}\le\gamma_n\mu^{\frac{n-2}{2}}, \ \ \ \ \int_{\mathbb B_1(0)}\U_\mu\,dx=\mathcal O(\mu^{\frac{n-2}{2}}) \ \ \ \mbox{and} \ \ \ \ \int_{\mathbb B_1(0)}\U_\mu^{p-1}dx\to0.$$
Moreover, as $\mu\to0$, the leading contribution comes from the region in which $\U_\mu$ is dominant. There,
$$(\U_\mu+\U_{\mu^{-1}})^p-\U_\mu^p-\U_{\mu^{-1}}^p=p\U_\mu^{p-1}\U_{\mu^{-1}}+\text{higher-order terms}.$$
More precisely, let us define
$$\mathcal G_\mu:=\U_\mu^{p-1}\U_{\mu^{-1}}^2+\U_{\mu^{-1}}^p\U_\mu.$$
By \eqref{elem2} and $|Z_\mu|\le\frac{n-2}{2}\U_\mu$, we have
\[
\big|R_p(\mu)-p\U_\mu^{p-1}\U_{\mu^{-1}}\big|\,|Z_\mu|\le C
\begin{cases}
\mathcal G_\mu & \text{in }\mathbb B_1(0),\\[1mm]
|x|^{-2n}\mathcal G_\mu(x^*) & \text{in }\R^n\setminus\mathbb B_1(0).
\end{cases}
\]
Indeed, writing $a=\U_\mu$ and $b=\U_{\mu^{-1}}$, the exterior bound is $C(b^{p-1}a^2+a^p b)$ since $a\le b$ there. Both monomials have degree $p+1=2^*$. Inversion gives
$\int_{|x|>1}|x|^{-2n}\mathcal G_\mu(x^*)\,dx=\int_{\mathbb B_1(0)}\mathcal G_\mu$.
Thus \eqref{r:basic} yields
\[
\Big|P_{\rm loc}(\mu)-p\int_{\R^n}\U_\mu^{p-1}\U_{\mu^{-1}}Z_\mu\Big|\le C\int_{\mathbb B_1(0)}\mathcal G_\mu=o(\mu^{n-2}).
\]
Moreover, after $x=\mu y$, since $|\U^{p-1}Z|\le\frac{n-2}{2}\U^p\in L^1(\R^n)$, by dominated convergence, we can say that
\begin{equation*}
\begin{aligned}
p\int_{\R^n}\U_\mu^{p-1}\U_{\mu^{-1}}Z_\mu\,dx & =\gamma_n\mu^{n-2}\,p\int_{\R^n}\U^{p-1}Z\,(1+\mu^4|y|^2)^{-\frac{n-2}{2}}dy 
\\& =\gamma_n\mu^{n-2}\Big(p\int_{\R^n}\U^{p-1}Z\,dy+o(1)\Big)
\end{aligned}
\end{equation*}
Finally, using
\begin{equation*}
p\int_{\R^n}\U^{p-1}Z\,dx=\frac{n-2}{2}\int_{\R^n}\U^p\,dx,
\end{equation*}
we obtain
\begin{equation}\label{Ploc}
P_{\mathrm{loc}}(\mu)=A_n\mu^{n-2}+o(\mu^{n-2}),
\end{equation}
where
\begin{equation}\label{Andef}
A_n:=\frac{n-2}{2}\gamma_n\int_{\R^n}\U^p\,dx>0.
\end{equation}

\subsection{Projection of the nonlocal interaction}\label{sub:nl}

We now compute
\begin{equation*}
P_{\mathrm{nl}}(\mu)=\int_{\R^n}\mathcal N(\W_\mu)Z_\mu\,dx.
\end{equation*}
Let us define the Hartree energy
\begin{equation}\label{Hartree}
H(v):=\iint_{\R^n\times\R^n}\frac{v(x)^qv(y)^q}{|x-y|^{n-\alpha}}\,dx\,dy.
\end{equation}
Its first variation is
\begin{equation*}
DH(v)[\phi]=2q\int_{\R^n}\mathcal N(v)\phi\,dx.
\end{equation*}
Using \eqref{Ymu} and Kelvin symmetry,
\begin{equation*}
\int_{\R^n}\mathcal N(\W_\mu)Z_{\mu^{-1}}\,dx
=-\int_{\R^n}\mathcal N(\W_\mu)Z_\mu\,dx,
\end{equation*}
and therefore
\begin{equation}\label{PnlH}
P_{\mathrm{nl}}(\mu)=\frac{1}{4q}\mu\frac{d}{d\mu}H(\W_\mu).
\end{equation}
The direct Hartree interaction between the two bubbles satisfies
\begin{equation}\label{hartreeint}
\int_{\R^n}(I_\alpha*\U_\mu^q)\U_{\mu^{-1}}^q\,dx
=h_{n,\alpha}\mu^{n-\alpha}+o(\mu^{n-\alpha}),
\end{equation}
where
\begin{equation}\label{hdef}
h_{n,\alpha}:=\kappa_{n,\alpha}\gamma_n^{\frac{n-\alpha}{n-2}}
\int_{\R^n}\U^q\,dx>0.
\end{equation}
Indeed, from \eqref{standardChoquard}, we have that
\begin{equation}\label{hI1}
\int_{\mathbb{R}^{n}} (I_\alpha*\U_\mu^q)\U_{\mu^{-1}}^q\,dx = \kappa_{n,\alpha} \int_{\mathbb{R}^{n}} \U_{\mu}^{r_{\alpha}} \U_{\mu^{-1}}^{q} \ dx.
\end{equation}
Now, recalling that
$$\U_{\mu}^{r_{\alpha}}(x) = \gamma_{n}^{r_{\alpha}} \frac{\mu^{\frac{n-\a}{2}}}{(\mu^2+|x|^{2})^{\frac{n-\a}{2}}} \ \ \ \mbox{and} \ \ \ \U_{\mu^{-1}}^{q}(x) = \gamma_{n}^{q} \frac{\mu^{\frac{n+\a}{2}}}{(1+\mu^2|x|^{2})^{\frac{n+\a}{2}}}$$
and letting $x=\frac{y}{\mu}$, we can rewrite \eqref{hI1} as
\begin{equation}\label{hI2}
\begin{aligned}
\int_{\mathbb{R}^{n}} (I_\alpha*\U_\mu^q)\U_{\mu^{-1}}^q\,dx & = \kappa_{n,\alpha} \int_{\mathbb{R}^{n}} \U_{\mu}^{r_{\alpha}} \U_{\mu^{-1}}^{q} \,dx \\&= \kappa_{n,\alpha} \gamma_{n}^{r_{\alpha}+q} \mu^{n-\a} \int_{\mathbb{R}^{n}} \frac{1}{(1+|y|^{2})^{\frac{n+\a}{2}}} \frac{1}{(\mu^{4}+|y|^{2})^{\frac{n-\a}{2}}} \ dy
\\& = \kappa_{n,\alpha} \gamma_{n}^{r_{\alpha}+q} \mu^{n-\a} \Bigg[\underbrace{\int_{\mathbb{R}^{n}} \frac{1}{|y|^{n-\a}} \frac{1}{(1+|y|^{2})^{\frac{n+\a}{2}}} \ dy}_{(I_1)} + o(1) \Bigg].
\end{aligned}
\end{equation}
Now, let us compute $(I_1)$. By \eqref{cost}, $(I_1)=\gamma_n^{-q}\int_{\R^n}\U^q\,dx$. Therefore, combining  \eqref{cost} and \eqref{hI2}, we have that \eqref{hartreeint} follows. \ \\
The next step is to compute and expand $H(\W_{\mu})$. \ \\
We recall that
$$H(\W_{\mu}) =\iint_{\R^n\times\R^n}\frac{\W^{q}_{\mu}(x) \W^{q}_{\mu}(y)}{|x-y|^{n-\alpha}}\,dx\,dy;$$ 
then, we observe that
\begin{equation*}
\begin{aligned}
\W^{q}_{\mu}(x) \W^{q}_{\mu}(y) & = (\U_{\mu}(x) + \U_{\mu^{-1}}(x))^{q}(\U_{\mu}(y) + \U_{\mu^{-1}}(y))^{q}
\\& = \left(\U^q_{\mu}(x) + \U^q_{\mu^{-1}}(x) + R_q(\mu)(x)\right)\left(\U^q_{\mu}(y) + \U^q_{\mu^{-1}}(y) + R_q(\mu)(y)\right),
\end{aligned}
\end{equation*}
with $R_q(\mu)$ as in \eqref{errnl}.
Therefore
\begin{equation}\label{Hexp}
\begin{aligned}
H(\W_{\mu}) & = \iint_{\R^n\times\R^n}\frac{\U^{q}_{\mu}(x) \U^{q}_{\mu}(y)}{|x-y|^{n-\alpha}}\,dx\,dy + \iint_{\R^n\times\R^n}\frac{\U^{q}_{\mu^{-1}}(x) \U^{q}_{\mu^{-1}}(y)}{|x-y|^{n-\alpha}}\,dx\,dy
\\& + \iint_{\R^n\times\R^n}\frac{\U^{q}_{\mu}(x) \U^{q}_{\mu^{-1}}(y)}{|x-y|^{n-\alpha}}\,dx\,dy + \iint_{\R^n\times\R^n}\frac{\U^{q}_{\mu^{-1}}(x) \U^{q}_{\mu}(y)}{|x-y|^{n-\alpha}}\,dx\,dy
\\& + \iint_{\R^n\times\R^n}\frac{\U^{q}_{\mu}(x) R_{q}(\mu)(y)}{|x-y|^{n-\alpha}}\,dx\,dy + \iint_{\R^n\times\R^n}\frac{\U^{q}_{\mu}(y) R_{q}(\mu)(x)}{|x-y|^{n-\alpha}}\,dx\,dy
\\& + \iint_{\R^n\times\R^n}\frac{\U^{q}_{\mu^{-1}}(x) R_{q}(\mu)(y)}{|x-y|^{n-\alpha}}\,dx\,dy + \iint_{\R^n\times\R^n}\frac{R_{q}(\mu)(x) \U^{q}_{\mu^{-1}}(y)}{|x-y|^{n-\alpha}}\,dx\,dy
\\& + \iint_{\R^n\times\R^n}\frac{R_{q}(\mu)(x) R_{q}(\mu)(y)}{|x-y|^{n-\alpha}}\,dx\,dy.
\end{aligned}
\end{equation}
Now, let us observe preliminarily that $H(\U_{\lambda})=H(\U)$, by scaling. \ \\
Furthermore, by symmetry and using \eqref{hartreeint}, it is easy to show that
\begin{equation*}
\begin{aligned}
\iint_{\R^n\times\R^n}\frac{\U^{q}_{\mu}(x)\U^{q}_{\mu^{-1}}(y)}{|x-y|^{n-\alpha}}\,dx\,dy + \iint_{\R^n\times\R^n}\frac{\U^{q}_{\mu^{-1}}(x) \U^{q}_{\mu}(y)}{|x-y|^{n-\alpha}}\,dx\,dy & = 2 \int_{\mathbb{R}^{n}} (I_{\alpha} * \U^{q}_{\mu}) \U^{q}_{\mu^{-1}} \ dx \\&= 2 h_{n,\a} \mu^{n-\a} + o(\mu^{n-\a}).
\end{aligned}
\end{equation*}
Hence, we can rewrite \eqref{Hexp} as
\begin{equation}\label{Hexp2}
H(\W_{\mu}) = 2H(\U) + 2h_{n,\a} \mu^{n-\a} + o(\mu^{n-\a}) + \mathfrak{R}_{\mu,\mu^{-1}}
\end{equation}
where
\begin{equation}\label{Rfrak}
\mathfrak{R}_{\mu,\mu^{-1}} : = 2 \underbrace{\int_{\mathbb{R}^{n}} (I_{\alpha}*\U_{\mu}^{q})R_{q}(\mu)}_{(I_{A})} + 2\underbrace{\int_{\mathbb{R}^{n}} (I_{\alpha}*\U_{\mu^{-1}}^{q})R_{q}(\mu)}_{(I_{B})}+ \underbrace{\int_{\mathbb{R}^{n}} (I_{\alpha}*R_{q}(\mu))R_{q}(\mu)}_{(I_{C})}.
\end{equation}
So the last step is to estimate $(I_{A}), (I_{B})$ and $(I_{C})$. \\ \\
\emph{Estimate of $(I_A)$ and $(I_B)$.} By Kelvin invariance $(I_A)=(I_B)$. Moreover, by \eqref{standardChoquard},
$$(I_A)=\kappa_{n,\a}\int_{\R^n}\U_\mu^{r_\a}R_q(\mu)\,dx$$
and, by \eqref{elem2}, Remark \ref{rem:regions} and $r_\a+q-1=p$,
\[
\U_\mu^{r_\a}R_q(\mu)\le C
\begin{cases}
\U_\mu^p\U_{\mu^{-1}} & \text{in }\mathbb B_1(0),\\[1mm]
\U_\mu \U_{\mu^{-1}}^p & \text{in }\R^n\setminus\mathbb B_1(0).
\end{cases}
\]
Hence, by \eqref{kelvinsplit} and \eqref{stimafondamentale},
\[
(I_A)=(I_B)\le C\int_{\R^n}\U_\mu^p\U_{\mu^{-1}}\,dx=\mathcal O(\mu^{n-2})=o(\mu^{n-\a}),
\]
because $n-\a<n-2$. \\ \\
\emph{Estimate of $(I_C)$.} Letting $s_\a:=\frac{2n}{n+\alpha}$ and applying the Hardy-Littlewood-Sobolev inequality, we get that
\begin{equation*}
|(I_{C})|\leq \bar{C} \|R_q(\mu)\|_{L^{s_\a}(\mathbb R^n)}^2.
\end{equation*}
By the estimate of $T_3$ in the proof of Proposition \ref{prop:error}, $\|R_q(\mu)\|_{L^{s_\a}(\mathbb R^n)}\le C\big(\mu^{n-2}|\log\mu|+\mu^{\frac{n+\a}{2}}\big)$, so that
\begin{equation}\label{Rqsquare}
\|R_q(\mu)\|^{2}_{L^{s_\a}(\mathbb R^n)} = o(\mu^{n-\a}),
\end{equation}
because $2(n-2)>n-\a$ and $n+\a>n-\a$.
Therefore, the direct Hartree interaction dominates the remaining mixed terms. Hence
\begin{equation}\label{HWexp}
H(\W_\mu)=2H(\U)+2h_{n,\alpha}\mu^{n-\alpha}+o(\mu^{n-\alpha}).
\end{equation}
We next differentiate the terms in \eqref{Hexp}. Set $D_\mu=\mu\partial_\mu$, and denote the direct interaction in \eqref{hI1} by $J$. By \eqref{hI2}, $J=C\mu^{n-\a}\int_{\R^n} k_\mu$, where
\[
k_\mu(y)=(1+|y|^2)^{-\frac{n+\a}{2}}(\mu^4+|y|^2)^{-\frac{n-\a}{2}}.
\]
Here $D_\mu k_\mu=-2(n-\a)\mu^4(\mu^4+|y|^2)^{-1}k_\mu$ tends to zero almost everywhere and is dominated by $C|y|^{-(n-\a)}(1+|y|^2)^{-\frac{n+\a}{2}} \in L^1$. Consequently,
$D_\mu J=(n-\a)h_{n,\a}\mu^{n-\a}+o(\mu^{n-\a})$. \ \\
For $a=\U_\mu$ and $b=\U_{\mu^{-1}}$, we have $|D_\mu a|\le Ca$ and $|D_\mu b|\le Cb$. On $b\le a$, differentiating $R_q=(a+b)^q-a^q-b^q$ and using $(a+b)^{q-1}-a^{q-1}=O(a^{q-2}b)$ gives $|D_\mu R_q|\le Ca^{q-1}b$. Interchanging $a,b$ on $a\le b$ yields $|D_\mu R_q|\le C\rho_\mu$ everywhere, where
\begin{equation}\label{rhomu}
\rho_\mu:=\begin{cases}
\U_\mu^{q-1}\U_{\mu^{-1}} & \text{in }\mathbb B_1(0),\\[1mm]
\U_{\mu^{-1}}^{q-1}\U_\mu & \text{in }\R^n\setminus\mathbb B_1(0).
\end{cases}
\end{equation}
By \eqref{elem2} we also have $0\le R_q(\mu)\le C\rho_\mu$. By \eqref{standardChoquard}, the logarithmic derivative of the potential of either single bubble is bounded by a constant times that potential. The preceding estimates thus give
$|D_\mu I_A|+|D_\mu I_B|=O(\mu^{n-2})$. Furthermore, by Hardy-Littlewood-Sobolev inequality and the $L^{s_\a}$ estimate for $\rho_\mu$ in Section~\ref{sec:error},
\[
 |D_\mu I_C|\le C\|R_q\|_{s_\a}\|D_\mu R_q\|_{s_\a}=o(\mu^{n-\a}).
\]
On compact subintervals of $(0,1)$ the bubbles are uniformly comparable to $\U$, providing integrable majorants for differentiation under the integrals. Since $\a>2$, we obtain
\[
\mu\frac{d}{d\mu}H(\W_\mu)=2(n-\a)h_{n,\a}\mu^{n-\a}+o(\mu^{n-\a}).
\]
Moreover, it follows from \eqref{PnlH} that
\begin{equation}\label{Pnl}
P_{\mathrm{nl}}(\mu)=B_{n,\alpha}\mu^{n-\alpha}+o(\mu^{n-\alpha}),
\end{equation}
where
\begin{equation}\label{Bdef}
B_{n,\alpha}:=\frac{n-\alpha}{2q}h_{n,\alpha}>0.
\end{equation}

\subsection{The remainder term}\label{sub:rem}\leavevmode
The two main terms in the expansion of $F$ are of order $\mu^{n-2}$, while $\e\asymp\mu^{\a-2}$ in the range of parameters in which we solve the reduced equation and $\mu^{\a-2}$ is much larger than $\mu^{n-2}$ because $\a<n$. Therefore the terms of order $\e$ must disappear from $F$ and we want to point out the three cancellations which make this possible. \ \\
\begin{enumerate}[label=(\roman*)]
\item \emph{The single bubbles do not contribute to the error.} Since $c_\e\U_\mu$ and $c_\e\U_{\mu^{-1}}$ are exact solutions, $S_\e(\mathcal V_\mu)$ contains only the interaction terms $R_p(\mu)$ and $\e R_{\mathcal N}(\mu)$ (see \eqref{SV}). With $\W_\mu$ in place of $c_\e\W_\mu$, the error would also contain $-\e\kappa_{n,\a}(\U_\mu^p+\U_{\mu^{-1}}^p)$, whose norm in $L^s(\R^n)$ is of order $\e$. \ \\
\item \emph{The self-interaction has zero projection.} Since $\int_{\R^n}\U_\lambda^{p+1}$ does not depend on $\lambda$, we have $\int_{\R^n}\mathcal N(\U_\mu)Z_\mu=\kappa_{n,\a}\int_{\R^n}\U_\mu^pZ_\mu=0$. This is the reason why in \eqref{r:split} the first nonlocal contribution is the interaction between the two bubbles. \ \\ 
\item \emph{The linear part of the remainder term is quadratic in $\eta(\mu)$.} The linearization of $S_\e$ at $\mathcal V_\mu$, evaluated at $Y_\mu$, is the derivative of the error with respect to the parameter. So it is of order $\eta(\mu)$, without any term of order $\e$.
\end{enumerate}
In order to state (iii) in a more precise way, for $\psi\in\mathcal D$ with $|\psi|\le C\W_\mu$ we set
\begin{equation}\label{Sprime}
S_\e'(\mathcal V_\mu)[\psi]:=\Delta\psi+f'(\mathcal V_\mu)\psi-\e\mathcal N'(\mathcal V_\mu)[\psi],
\end{equation}
where $\mathcal N'(\mathcal V_\mu)$ is the derivative of $\mathcal N$ at $\mathcal V_\mu$, that is
$$\mathcal N'(\mathcal V_{\mu})[\psi]=q\big(I_\a*(\mathcal V_{\mu}^{q-1}\psi)\big)\mathcal V_{\mu}^{q-1}+(q-1)\big(I_\a*\mathcal V_{\mu}^q\big)\mathcal V_{\mu}^{q-2}\psi.$$

\begin{lemma}\label{lem:cancel}
Let $D_\mu=\mu\partial_\mu$ with $\e$ fixed. Then
\begin{equation}\label{cancel}
S_\e'(\mathcal V_\mu)[Y_\mu]=c_\e^{-1}D_\mu S_\e(\mathcal V_\mu)=c_\e^{p-1}D_\mu R_p(\mu)-\e c_\e^{2q-2}D_\mu R_{\mathcal N}(\mu)
\end{equation}
and, if $\e\le C_0\mu^{\a-2}$, it holds that
\begin{equation}\label{cancelest}
\|S_\e'(\mathcal V_\mu)[Y_\mu]\|_s\le C\eta(\mu).
\end{equation}
\end{lemma}

\begin{proof}

Firstly, let us note that, since $c_\e$ does not depend on $\mu$, we have $D_\mu\mathcal V_\mu=c_\e Y_\mu$ and the first equality in \eqref{cancel} is given by the chain rule; instead, the second one follows from \eqref{SV}. Let us show explicitly how the terms of order $\e$ cancel. Indeed, by \eqref{NU}, we have
\[p\W_\mu^{p-1}Y_\mu=D_\mu\W_\mu^p=-\Delta Y_\mu+D_\mu R_p(\mu),\]
and
\[\mathcal N'(\W_\mu)[Y_\mu]=D_\mu\mathcal N(\W_\mu)=\kappa_{n,\a}(-\Delta Y_\mu)+D_\mu R_{\mathcal N}(\mu),\]
because $-\Delta Y_\mu=D_\mu(\U_\mu^p+\U_{\mu^{-1}}^p)$. Hence, by homogeneity,
\[
S_\e'(\mathcal V_\mu)[Y_\mu]=\big(c_\e^{p-1}-1-\e\kappa_{n,\a}c_\e^{2q-2}\big)(-\Delta Y_\mu)+c_\e^{p-1}D_\mu R_p(\mu)-\e c_\e^{2q-2}D_\mu R_{\mathcal N}(\mu)
\]
and the first coefficient vanishes by \eqref{eqc}. In other words, the term $(c_\e^{p-1}-1)(-\Delta Y_\mu)$ of the local part, which is of order $\e$, is cancelled exactly by the nonlocal part. \ \\
Now we prove \eqref{cancelest}. We recall that $D_\mu\U_\mu=Z_\mu$ and $D_\mu\U_{\mu^{-1}}=-Z_{\mu^{-1}}$; therefore, we have
\[
D_\mu R_p(\mu)=p\big(\W_\mu^{p-1}-\U_\mu^{p-1}\big)Z_\mu-p\big(\W_\mu^{p-1}-\U_{\mu^{-1}}^{p-1}\big)Z_{\mu^{-1}} ,
\]
which is the sum of the terms $(2)$ and $(3)$ in the proof of \ref{prel:c} of Lemma \ref{lem:prelim}. \\
Thus $\|D_\mu R_p(\mu)\|_s\le C\eta(\mu)$. \ \\
Instead, for the nonlocal part, we use \eqref{RNMU}.
Now we note that, for every $t>0$ and $\U_{\mu^{-1}}=b\le a=\U_\mu$, the chain rule gives
\[
 |D_\mu((a+b)^t-a^t)|\le Ca^{t-1}b,
\]
since $|(a+b)^{t-1}-a^{t-1}|\le Ca^{t-2}b$. Instead, on $a\le b$, the bound is $Cb^t$. So, taking $t=q-1$ and using $|D_\mu\U_\mu^{r_\a}|\le C\U_\mu^{r_\a}$, we get
\[
|D_\mu T_1|\le C
\begin{cases}
\U_\mu^{p-1}\U_{\mu^{-1}} & \text{in }\mathbb B_1(0),\\[1mm]
\U_\mu^{r_\a}\U_{\mu^{-1}}^{q-1} & \text{in }\R^n\setminus\mathbb B_1(0),
\end{cases}
\]
and these are the functions used to estimate $T_1$ in Section \ref{sec:error}. \ \\
Moreover, the term $D_\mu T_2$ has the same norm, by Kelvin invariance. Finally, since 
$$|D_\mu\W_\mu^{q-1}|\le C\W_\mu^{q-1} \qquad \mbox{and} \qquad |R_q(\mu)|+|D_\mu R_q(\mu)|\le C\rho_\mu,$$
with $\rho_\mu$ as in \eqref{rhomu} and using \eqref{HLS} we have that
\[
\|D_\mu T_3\|_s\le C\big(\|D_\mu R_q(\mu)\|_{s_\a}+\|R_q(\mu)\|_{s_\a}\big)\le C\|\rho_\mu\|_{s_\a},
\]
which is the quantity estimated in Section \ref{sec:error}. So $\|D_\mu R_{\mathcal N}(\mu)\|_s$ has the same bound as the term $(I_2)$ in the proof of Proposition \ref{prop:error} and, as there, $\e\|D_\mu R_{\mathcal N}(\mu)\|_s\le C\eta(\mu)$ for $\e\le C_0\mu^{\a-2}$. This gives \eqref{cancelest}.
\end{proof}

\begin{remark}\label{rem:cancel}
The identity \eqref{cancel} is essential to cover the whole range of $\a$. Indeed, if we estimate the local part of $\mathfrak L_\mu$ by \ref{prel:c} of Lemma \ref{lem:prelim} and the nonlocal part by \eqref{NQs}, separately, we only get
\[
\Big|\int_{\R^n}\mathfrak L_\mu Z_\mu\,dx\Big|\le C\big(\e+\eta(\mu)\big)\eta(\mu).
\]
For $3\le n\le6$ this is enough, since $\e\,\eta(\mu)=o(\mu^{n-2})$ when $\e\asymp\mu^{\a-2}$. For $n\ge7$, instead, we have
\[
\e\,\eta(\mu)\asymp\mu^{\a-2+\frac{n+2}{2}},
\]
which is $o(\mu^{n-2})$ if and only if $\a>\frac{n-2}{2}$. Therefore, for $n\ge7$ and $2<\a\le\frac{n-2}{2}$, the direct estimate does not allow us to solve the reduced equation, and the cancellation in \eqref{cancel} is needed.
\end{remark}

\begin{proposition}\label{prop:rem}
For every $2<\a<n$, it holds that
$$|\Theta(\mu)|\le C\eta^{2}(\mu)=o(\mu^{n-2}).$$
\end{proposition}
\begin{proof}
Firstly, we recall the definition of $\Theta(\mu)$ given in \eqref{Fsplit}. Therefore, we write
\[
S_\e(\mathcal V_{\mu}+\phi)-S_\e(\mathcal V_{\mu})=\underbrace{\Delta\phi+f'(\mathcal V_{\mu})\phi-\e\mathcal N'(\mathcal V_{\mu})[\phi]}_{{\mathfrak L_{\mu}}}+\underbrace{Q(\phi)-\e\big[\mathcal N(\mathcal V_{\mu}+\phi)-\mathcal N(\mathcal V_{\mu})-\mathcal N'(\mathcal V_{\mu})[\phi]\big]}_{{\mathfrak Q_{\mu}}}.
\]
\emph{Linear part.} Let us note that, by \eqref{Sprime}, $\mathfrak L_\mu=S_\e'(\mathcal V_\mu)[\phi]$. Moreover, the operator $S_\e'(\mathcal V_\mu)$ is symmetric: this is clear for $\Delta$ and for the multiplication operators, while for the remaining term it follows from the symmetry of the kernel, since
\[
\int_{\R^n}\big(I_\a*(\mathcal V_\mu^{q-1}\psi)\big)\mathcal V_\mu^{q-1}\varphi\,dx=\iint_{\R^n\times\R^n}\frac{\mathcal V_\mu^{q-1}(y)\psi(y)\,\mathcal V_\mu^{q-1}(x)\varphi(x)}{|x-y|^{n-\a}}\,dx\,dy .
\]
Now, since $\mathcal V_\mu,\phi\in\DK$ we have that $\mathcal K^\sharp\mathfrak L_\mu=\mathfrak L_\mu$; so, as in \eqref{kelvinproj}, we know that 
$$\int_{\R^{n}}{\mathfrak L_{\mu}}Z_\mu=\frac12\int_{\R^{n}}{\mathfrak L_{\mu}}Y_\mu$$
and using \eqref{cancel}, we can easily obtain 
\[
\int_{\R^n}{\mathfrak L_{\mu}}\,Z_\mu=\frac12\int_{\R^n}\phi\;S_\e'(\mathcal V_\mu)[Y_\mu]=\frac1{2c_\e}\int_{\R^n}\phi\;\mu\partial_\mu S_\e(\mathcal V_\mu).
\]
Hence H\"older's and Sobolev's inequalities, \eqref{cancelest} and \eqref{phiest} imply
\[
\Big|\int_{\R^n}\mathfrak L_\mu Z_\mu\Big|\;\le C\|\phi\|\,\|S_\e'(\mathcal V_\mu)[Y_\mu]\|_s\le C\eta^{2}(\mu).
\]
\emph{Quadratic part.} Write $\W=\W_\mu$, $\mathcal V=\mathcal V_\mu$ and $R=\mathcal N(\mathcal V+\phi)-\mathcal N(\mathcal V)-\mathcal N'(\mathcal V)[\phi]$. We note that, by \eqref{phiest}, $\mathcal V+t\phi$ is comparable to $\W$ uniformly for $0\le t\le1$. This is the point where the pointwise condition is used again: the second derivative of $\mathcal N$ contains the powers $q-2$ and $q-3$, which are singular at $0$ when $q<2$. More precisely, with $v_t:=\mathcal V+t\phi$, we have 
$$R=\int_0^1(1-t)\,\mathcal N''(v_t)[\phi,\phi]\,dt$$
and
\begin{align*}
\mathcal N''(v)[\phi,\phi]={}&q(q-1)\big(I_\a*(v^{q-2}\phi^2)\big)v^{q-1}+2q(q-1)\big(I_\a*(v^{q-1}\phi)\big)v^{q-2}\phi\\
&+(q-1)(q-2)\big(I_\a*v^q\big)v^{q-3}\phi^2 .
\end{align*}
Now, applying Taylor's formula with integral remainder to $t\mapsto\mathcal N(\mathcal V+t\phi)$ on $[0,1]$, using that $\mathcal V+t\phi$ is comparable to $\W$ for every $t\in[0,1]$ and recalling that $|Z_\mu|\le C\W$, thanks to the symmetry of the kernel, we obtain that
\begin{align*}
\left|\int_{\R^n}R Z_\mu\right|
\le C\int_{\R^n}(I_\a*\W^q)\W^{q-2}\phi^2
\quad+C\int_{\R^n}\big(I_\a*(\W^{q-1}|\phi|)\big)\W^{q-1}|\phi|.
\end{align*}
Moreover, by \eqref{IWq}, the first term is bounded by $C\int_{\R^n}\W^{p-1}\phi^2\le C\|\phi\|^2$. Instead, by Hardy-Littlewood-Sobolev inequality, we have that the second is at most $C\|\W^{q-1}\phi\|_{s_\a}^2\le C\|\phi\|^2$.\ \\
Finally, for the local remainder, \eqref{Qpt} gives the same bound after testing against $Z_\mu$. Consequently $|\Theta(\mu)|\le C\eta(\mu)^2=o(\mu^{n-2})$ by \eqref{eta}.
\end{proof}

\subsection{Solution of the reduced equation}\label{sub:solve}
Now, combining \eqref{Ploc} and \eqref{Pnl} with \eqref{Fsplit}, \eqref{r:split} and Proposition \ref{prop:rem}, and using that $\e\,o(\mu^{n-\a})+\mathcal O(\e\mu^{n-2})=o(\mu^{n-2})$ for $\e\le C_0\mu^{\a-2}$, we get
\begin{equation}\label{r:F}
F(\mu)=c_\e^pA_n\mu^{n-2}-\e c_\e^{2q-1}B_{n,\a}\mu^{n-\a}+o(\mu^{n-2}).
\end{equation}
Therefore, the leading reduced equation is 
\begin{equation}\label{lead}
A_n\mu^{n-2}-\e B_{n,\alpha}\mu^{n-\alpha}=0.
\end{equation}
Equivalently,
\begin{equation*}
\e=\frac{A_n}{B_{n,\alpha}}\mu^{\alpha-2}.
\end{equation*}
Thus, for $\e\to0^+$,
\begin{equation}\label{muasympt}
\mu=\left(\frac{\e B_{n,\alpha}}{A_n}\right)^{\frac1{\alpha-2}}(1+o(1)).
\end{equation}
This determines the scale of the Kelvin-symmetric two-bubble configuration $\W_\mu=\U_\mu+\U_{\mu^{-1}}$.

\subsection{Proof of the main result for two bubbles}\label{sub:two-proof}
\begin{proof}[Proof of Theorem \ref{thm:main} for two bubbles]
Let $\tau_\e:=\big(c_\e^{2q-1-p}\frac{B_{n,\a}}{A_n}\e\big)^{\frac1{\a-2}}$ and $\mu=\tau_\e t$ with $t\in[\frac12,2]$. Now, for $\e$ small, using \eqref{expansion} and \eqref{C0choice} and the fact that $\mu<\mu_0$, we have $\e\le C_0\mu^{\a-2}$; hence \eqref{r:F} becomes
\[
F(\tau_\e t)=c_\e^pA_n\tau_\e^{n-2}\big[t^{n-2}-t^{n-\a}+o(1)\big]\qquad\text{uniformly for }t\in\Big[\frac12,2\Big].
\]
Now, since $n-\a<n-2$, the bracket is negative at $t=\frac12$ and positive at $t=2$ and $t\mapsto F(\tau_\e t)$ is continuous by Proposition \ref{prop:phi}. Therefore, by the intermediate value theorem there is $t_\e\in(\frac12,2)$ with $F(\tau_\e t_\e)=0$. At this zero the uniform expansion gives $t_\e^{n-\a}(t_\e^{\a-2}-1)=o(1)$. The first factor is bounded away from zero, hence $t_\e\to1$ and $\mu_\e:=\tau_\e t_\e$ satisfies \eqref{muasympt}. \ \\
Then $u_\e:=\mathcal V_{\mu_\e}+\phi_{\mu_\e}$ solves \eqref{c} with $\mathfrak c\|Y_{\mu_\e}\|^2=-2F(\mu_\e)=0$, hence $\mathfrak c=0$ by \ref{prel:b} of Lemma \ref{lem:prelim}. Finally $u_\e\ge\frac12\mathcal V_{\mu_\e}>0$ by \eqref{phiest}, so $u_\e$ is a positive, radial and Kelvin invariant solution of \eqref{pb}. \ \\
Moreover 
$$\frac{u_\e}{c_\e\W_{\mu_\e}}-1=\frac{\phi_{\mu_\e}}{c_\e\W_{\mu_\e}},$$
so that \eqref{relerr} follows from \eqref{phistar}.Therefore, since $\mu_\e=\tau_\e(1+o(1))$, this coincides with the thesis of (i) of Theorem \ref{thm:main} with $k=1$.
\end{proof}

\begingroup
\section{Towers with an arbitrary number of bubbles}\label{sec:tower}
\noindent In this section we prove Theorem \ref{thm:main} for towers of $2k$ bubbles with $k\ge2$ and for towers of $2k+1$ bubbles with $k\ge1$. We only describe the steps that differ from Sections \ref{sec:error}--\ref{sec:reduced}.

\subsection{Setting}
For $0<\mu_1<\dots<\mu_k<1$ we consider
\[
\W_{\boldsymbol\mu}:=\sum_{j=1}^k\big(\U_{\mu_j}+\U_{\mu_j^{-1}}\big)\quad(\text{even case}),\qquad
\W_{\boldsymbol\mu}:=\U+\sum_{j=1}^k\big(\U_{\mu_j}+\U_{\mu_j^{-1}}\big)\quad(\text{odd case}),
\]
and $\mathcal V_{\boldsymbol\mu}:=c_\e \W_{\boldsymbol\mu}\in\DK$. Since $\W_{\boldsymbol\mu}$ is Kelvin invariant and the bubbles off the unit scale occur in reciprocal pairs, it is enough to specify the scales $\mu_1<\dots<\mu_k$ below $1$. We set
\[
\mu_{k+1}:=\mu_k^{-1}\ \ (\text{even case}),\qquad \mu_{k+1}:=1\ \ (\text{odd case}),
\]
so that $\U_{\mu_{k+1}}$ is the bubble that follows $\U_{\mu_k}$ in the tower and we introduce, for all $j=1,\dots,k$, as in the two-bubble case, the ratios of consecutive scales
\[
\rho_j:=\frac{\mu_j}{\mu_{j+1}},\qquad \mbox{with} \qquad \rho_0:=0 .
\]
Thus $\rho_k=\mu_k^2$ in the even case and $\rho_k=\mu_k$ in the odd case and, by Kelvin symmetry, the remaining ratios are $\rho_{k-1},\dots,\rho_1$ in the even case (none if $k=1$) and $\rho_k,\dots,\rho_1$ in the odd case. \ \\
We denote by $\ell\in\{2k,2k+1\}$ the number of bubbles of the tower and by $\lambda_1<\dots<\lambda_\ell$ their scales, so that $\lambda_j=\mu_j$ for $1\le j\le k+1$ and $\lambda_{\ell+1-j}=\lambda_j^{-1}$; we also set $\U_i:=\U_{\lambda_i}$ for $i=1,\dots,\ell$ (in particular $\U_{k+1}=\U$ in the odd case). Notice that, given $\theta$ and $\boldsymbol t$ below, the scales are determined recursively by $\mu_j=\mu_{j+1}\rho_j$. \ \\
Now, we fix $\theta>0$ small, $\boldsymbol t\in\mathcal T:=\left[\frac12,2\right]^k$ and we choose, for all $j=1, \cdots, k$,
\begin{equation}\label{Tpar}
\rho_j=\theta\,t_j \qquad \mbox{and} \qquad \e\le C_0\,\theta^{\frac{\a-2}{2}} .
\end{equation}
For two bubbles ($k=1$, even case), taking $t_1=1$, we have $\theta=\mu^2$ and the inequality in \eqref{Tpar} is the condition $\e\le C_0\mu^{\a-2}$ of Section \ref{sec:error}. \ \\
We point out also that all the constants below are uniform in $\boldsymbol t\in\mathcal T$ and we write $\eta_\theta:=\eta(\theta^{\frac12})$. \ \\ 
Now, let us introduce the dilation directions, which are, for all $j=1,\cdots, k$,
\[
Y_j:=\mu_j\partial_{\mu_j}\W_{\boldsymbol\mu}=Z_{\mu_j}-Z_{\mu_j^{-1}}\in\DK
\]
and 
$$K_{\boldsymbol\mu}^\perp:=\{\phi\in\DK:\langle\phi,Y_j\rangle=0,\ j=1,\dots,k\}.$$
We can observe that, as in \eqref{ortho}, 
$$\langle\phi,Y_j\rangle=2\langle\phi,Z_{\mu_j}\rangle$$
for all $\phi\in\DK$.\ \\
In particular, in the odd case the central bubble gives no direction: since $\mathcal KZ=-Z$, we have $\langle\phi,Z\rangle=0$ for every $\phi\in\DK$ and $\int gZ=0$ for every $g$ with $\mathcal K^\sharp g=g$. \ \\
Hence in both cases there are $k$ parameters and $k$ directions. \ \\
We note also that in this case the error is given by
$$S_\e(\mathcal V_{\boldsymbol\mu})=c_\e^pR_p-\e c_\e^{2q-1}R_{\mathcal N},$$
where
$$R_p:=\W_{\boldsymbol\mu}^p-\sum \U_\lambda^p \qquad \mbox{and} \qquad R_{\mathcal N}:=\mathcal N(\W_{\boldsymbol\mu})-\kappa_{n,\a}\sum \U_\lambda^p.$$

\subsection{Localization}
Let us define $d_0:=0$, $d_\ell:=+\infty$ and $d_j:=\sqrt{\lambda_j\lambda_{j+1}}$ for $1\le j<\ell$. We set
\begin{equation}\label{localizzazione}
A_j:=\{d_{j-1}\le|x|\le d_j\},\quad j=1,\dots,\ell .
\end{equation}
In the even case $d_k=1$, so the first $k$ annuli cover $\mathbb B_1(0)$. In the odd case $A_{k+1}=\{d_k\le|x|\le d_k^{-1}\}$ is the region of the central bubble.

\smallskip
\noindent\emph{Pair principle.} Let $\mathfrak D_Ru:=R^{-\frac{n-2}{2}}u\left(\frac{\cdot}{R}\right)$. Then 
$$\mathfrak D_R\U_\lambda=\U_{R\lambda} \qquad \mbox{and} \qquad \mathfrak D_RZ_\lambda=Z_{R\lambda}.$$
Furthermore,
\[
\big(\U_{\mu_j},\U_{\mu_{j+1}}\big)=\mathfrak D_{d_j}\big(\U_\varrho,\U_{\varrho^{-1}}\big),\qquad \mbox{with} \qquad \varrho=\rho_j^{1/2} \qquad \mbox{and} \qquad \{|x|\le d_j\}=d_j\mathbb B_1(0).
\]

\begin{remark}
We observe that the $L^s$ norm of a product of bubbles of degree $p$, the $L^{s_\a}$ norm of a product of degree $q$ and the integral of a product of degree $p+1$ are invariant under $\mathfrak D_R$. Hence every estimate of Sections \ref{sec:error}--\ref{sec:reduced} involving only $\U_\mu$ and $\U_{\mu^{-1}}$ holds for two consecutive bubbles $\U_{\mu_j},\U_{\mu_{j+1}}$, with $\mu=\rho_j^{1/2}$ and $\mathbb B_1(0)$ replaced by $\{|x|\le d_j\}$.
\end{remark}
\noindent
The next lemma quantifies the separation of the scales: on each annulus $A_j$ the bubble $\U_j$ dominates, the bubbles which are not adjacent to it are smaller by a factor $\theta^{\frac{n-2}{2}}$ and the interaction integral of two different bubbles is $\mathcal O(\theta^{\frac{n-2}{2}})$.

\begin{lemma}\label{lem:loc}
For every $\theta$ sufficiently small, 
\begin{enumerate}[label=(\alph*)]
\item\label{loc:a} if $\lambda$ and $\nu$  are two scales of the tower such that $\lambda<\nu$, then 
$$\U_\lambda\le C\left(\frac{\lambda}{\nu}\right)^{\frac{n-2}{2}}\U_{\nu} \qquad \mbox{in} \qquad \{|x|\ge\nu\}$$
and 
$$\U_{\nu}\le C\left(\frac{\lambda}{\nu}\right)^{\frac{n-2}{2}}\U_\lambda \qquad \mbox{in} \qquad \{|x|\le\lambda\};$$
\item\label{loc:b}
Recall that $\U_1,\ldots,\U_\ell$ denote the bubbles of the tower, ordered by increasing scale, and set $\U_0=\U_{\ell+1}=0$. Therefore, for each $j=1,\ldots,\ell$, the annulus $A_j$ defined in \eqref{localizzazione} satisfies
\[
  \U_i(x)\le \U_j(x)
  \qquad \text{for every }x\in A_j
  \text{ and every }i=1,\ldots,\ell.
\]
Moreover, throughout $A_j$,
\[
  \sum_{\substack{1\le i\le\ell\\ |i-j|\ge2}} \U_i(x)
  \le C\theta^{\frac{n-2}{2}}
       \bigl(\U_{j-1}(x)+\U_{j+1}(x)\bigr).
\]
In particular, when $\ell=2k+1$, the dominant bubble on the central
annulus $A_{k+1}$ is $\U_{k+1}=\U$, and its two neighbours are
$\U_k=\U_{\mu_k}$ and $\U_{k+2}=\U_{\mu_k^{-1}}$;
\item\label{loc:c} for any two bubbles $\U_\lambda\neq \U_{\nu}$ of the tower, it holds that
$$\int_{\R^n}\U_\lambda^p\U_{\nu}\le C\left(\frac{\min\{\lambda,\nu\}}{\max\{\lambda,\nu\}}\right)^{\frac{n-2}{2}}\le C\theta^{\frac{n-2}{2}}.$$
\end{enumerate}
\end{lemma}
\begin{proof}
\ref{loc:a} It follows directly observing that
$$\gamma_n2^{-\frac{n-2}{2}}\min\{\lambda^{-\frac{n-2}{2}},\lambda^{\frac{n-2}{2}}|x|^{2-n}\}\le \U_\lambda\le\gamma_n\min\{\lambda^{-\frac{n-2}{2}},\lambda^{\frac{n-2}{2}}|x|^{2-n}\}.$$ \ref{loc:b} In this proof we write $\mu_i:=\lambda_i$ for every $i=1,\dots,\ell$, which is consistent with the definition of $\mu_{k+1}$. In order to get the claim we fix $x\in A_j$. Now, by Remark~\ref{rem:regions} and using the pair principle, $\U_{\mu_j}(x)$ dominates both adjacent bubbles. Indeed, $|x|\ge d_{j-1}$ places $x$ on the side of the inner interface where $\U_{\mu_j}\ge \U_{\mu_{j-1}}$, while $|x|\le d_j$ gives $\U_{\mu_j}\ge \U_{\mu_{j+1}}$ at the outer interface. Iterating these comparisons towards either end of the tower yields $\U_{\mu_i}(x)\le \U_{\mu_j}(x)$ for every $i$. \\
Next, we estimate the nonadjacent bubbles. In particular, if $i\le j-2$, then $|x|\ge d_{j-1}\ge\mu_{j-1}$; so \ref{loc:a} gives
\begin{equation}
\U_{\mu_i}(x)\le C\left(\frac{\mu_i}{\mu_{j-1}}\right)^{\frac{n-2}{2}}\U_{\mu_{j-1}}(x)\le C\theta^{\frac{n-2}{2}} \U_{\mu_{j-1}}(x).
\end{equation}
Similarly, if $i\ge j+2$, then $|x|\le d_j\le\mu_{j+1}$ and
\begin{equation}
\U_{\mu_i}(x)\le C\left(\frac{\mu_{j+1}}{\mu_i}\right)^{\frac{n-2}{2}}\U_{\mu_{j+1}}(x)\le C\theta^{\frac{n-2}{2}} \U_{\mu_{j+1}}(x).
\end{equation}
In each case the scale ratio is at most $2\theta$, since it is a product of one or more consecutive ratios, each bounded by $2\theta<1$. Summing over the two ranges of indices proves the second assertion of the claim. At either end of the tower only the estimate involving the existing neighbour is needed. On the central annulus of an odd tower, the same argument applies with $\U_{\mu_k}$ and $\U_{\mu_k^{-1}}$ as the two neighbours of $\U$. \ \\
\ref{loc:c} It follows by applying \eqref{stimafondamentale} to the rescaled pair and using Kelvin invariance to exchange the two bubbles.
\end{proof}

\subsection{The error}
\begin{proposition}\label{prop:Terror}
Let us assume \eqref{Tpar}. Then
\[
\|S_\e(\mathcal V_{\boldsymbol\mu})\|_s\le C\eta_\theta,\qquad |S_\e(\mathcal V_{\boldsymbol\mu})|\le C\W^p_{\boldsymbol\mu}\quad\text{in }\R^n .
\]
Moreover, for $D_j:=\mu_j\partial_{\mu_j}$ at fixed $\e$ and fixed remaining inner scales,
\[
\|D_jS_\e(\mathcal V_{\boldsymbol\mu})\|_s\le C\eta_\theta,\qquad 1\le j\le k .
\]
\end{proposition}
\begin{proof}
On each annulus $A_i$, the bubble $\U_i$ dominates and, by
Lemma~\ref{lem:loc}, the sum of the remaining bubbles is bounded by
$C(\U_{i-1}+\U_{i+1})$, with the missing neighbour omitted at either
end of the tower. \ \\
Hence, for $t=p,q$, using \eqref{elem1} and \eqref{elem2} we obtain that
\[
  0\le \W_{\boldsymbol\mu}^t-\sum_{m=1}^{\ell} \U_m^t
  \le C\U_i^{t-1}(\U_{i-1}+\U_{i+1})
  \qquad\text{in }A_i .
\]
The same bound holds for the absolute value of the logarithmic derivative. \ \\
Indeed, $|D_j\U_m|\le C\U_m$ and the coefficient of $D_j\U_i$ in the derivative is bounded by $C\U_i^{t-2}(\U_{i-1}+\U_{i+1})$. \ \\
Now, we apply the decomposition \eqref{RNMU}. In particular, on $A_i$, the term $\U_i^{r_\a}(\W_{\boldsymbol\mu}^{q-1}-\U_i^{q-1})$ is bounded by
$C\U_i^{p-1}(\U_{i-1}+\U_{i+1})$, while the sum of the corresponding
terms with $m\ne i$ is bounded by $C\U_i^{q-1}(\U_{i-1}^{r_\a}+\U_{i+1}^{r_\a})$. \ \\
These bounds also hold after applying $D_j$, by the same calculation and $|D_j\U_m|\le C\U_m$. For the convolution term we use the Hardy-Littlewood-Sobolev inequality as in Proposition~\ref{prop:error}, applied to the mixed density estimated above with $t=q$ and to its derivative. Thus all the resulting bounds are sums of the two-bubble
estimates on the side where $\U_i$ dominates. For each adjacent pair the rescaled parameter is comparable to $\theta^{\frac 12}$, so \eqref{Tpar} allows us to apply Proposition~\ref{prop:error} with a uniform constant. Summing over the annuli gives both $L^s$ estimates. Finally, the global pointwise bound follows directly from \eqref{IWq} and
$r_\a+q-1=p$.
\end{proof}

\subsection{The linear theory}
\begin{lemma}\label{lem:Tlinear}
There exist $\theta_0,\e_0,C>0$ such that, for every $\theta<\theta_0$, $\e<\e_0$ and $\boldsymbol t\in\mathcal T$, it holds that
$$\|\Pi^\perp_{\boldsymbol\mu}\mathcal L_{\boldsymbol\mu}(\phi)\|\ge C\|\phi\|$$
for every $\phi\in K^\perp_{\boldsymbol\mu}$. Moreover, the operator $\Pi^\perp_{\boldsymbol\mu}\mathcal L_{\boldsymbol\mu}$ is invertible on $K^\perp_{\boldsymbol\mu}$.
\end{lemma}
\begin{proof}
We argue as in Lemma \ref{lem:linear}. Assume that there exist $\theta_m\to0$, $\e_m\to0$ and $\boldsymbol t_m\in\mathcal T$, with scales determined by $\rho_{j,m}=\theta_m t_{j,m}$, and $\phi_m\in K^\perp_{\boldsymbol\mu_m}$, $\|\phi_m\|=1$ and 
$$\phi_m-i^*(f'(\mathcal V_m)\phi_m)=h_m+\sum_{j=1}^{k}c_{j,m}Y_{j,m}$$
with $h_m\in K^\perp_{\boldsymbol\mu_m}$ and $\|h_m\|\to0$. 
In the following we want to point out these three new points. \ \\ \\
\emph{The multipliers.} By \ref{loc:c} of Lemma \ref{lem:loc}, it holds that
$$\langle Y_j,Z_{\mu_l}\rangle=\|Z\|^2\delta_{jl}+o(1).$$
Moreover, testing it with $Z_{\mu_{l,m}}$ and since 
$$\langle\phi_m,Z_{\mu_{l,m}}\rangle=\langle h_m,Z_{\mu_{l,m}}\rangle=0,$$
by pair principle, as in \ref{prel:c} of Lemma \ref{lem:prelim}, we get
\[\sum_{j=1}^{k}c_{j,m}\langle Y_{j,m},Z_{\mu_{l,m}}\rangle=-\int_{\R^{n}} \big(f'(\mathcal V_m)-p\U_{\mu_{l,m}}^{p-1}\big)Z_{\mu_{l,m}}\phi_m=o(1).\]
Hence $c_{j,m}\to0$. \ \\ \\
\emph{Blow-up at every scale.} Let us fix $j\le k$ and let us consider
$$\tilde\phi_m(y):=\mu_{j,m}^{\frac{n-2}{2}}\phi_m(\mu_{j,m}y).$$
Now, after this rescaling, the bubbles with larger scale tend to $0$ uniformly and those with smaller scale tend to $0$ uniformly on compact sets of $\R^n\setminus\{0\}$. Hence the weak limit of $\tilde\phi_m$ solves $-\Delta\tilde\phi=p\U^{p-1}\tilde\phi$ in $\R^n\setminus\{0\}$, and so in $\R^n$, since a point has zero capacity. \ \\
Furthermore, it is radial and orthogonal to $Z$; hence $\tilde\phi=0$ and, using Lemma \ref{lem:compact}, we obtain that
$$\int_{\R^{n}} \U_{\mu_{j,m}}^{p-1}\phi_m^2\to0.$$ \ \\ \\
\emph{The central bubble.} In the odd case the weak limit of $\phi_m$ is a radial solution of $-\Delta\phi=p\U^{p-1}\phi$ away from the origin and hence in $\R^n$, since a point has zero capacity. Thus $\phi=aZ$. Therefore, since $\mathcal K\phi=\phi$ and $\mathcal KZ=-Z$, we easily get $a=0$ and so $\int_{\R^{n}} \U^{p-1}\phi_m^2\to0$. \ \\
By Kelvin invariance the same holds for the bubbles $\U_{\mu_j^{-1}}$. Since $f'(\mathcal V_m)\le C\sum \U_\lambda^{p-1}$, we get $\int_{\R^{n}} f'(\mathcal V_m)\phi_m^2\to0$ and testing it with $\phi_m$ this gives $\|\phi_m\|\to0$, which is a contradiction. Finally, invertibility follows from the Fredholm alternative theorem as in the proof of Lemma \ref{lem:linear}.
\end{proof}

\subsection{The projected problem}
Let us point out that, thanks to Lemma \ref{lem:post}, which is already stated for a tower with a finite number of bubbles, the projected problem can be solved as for two bubbles.

\begin{proposition}\label{prop:Tphi}
There exist $\delta,\Lambda,\theta_0,\e_0>0$ such that, for every $\theta<\theta_0$, $\e<\e_0$, $\boldsymbol t\in\mathcal T$ and assuming \eqref{Tpar}, we can say that the projected problem \eqref{1eq} has a unique solution $\phi_{\boldsymbol\mu}$ in 
$$\mathcal B_{\boldsymbol\mu}:=\{\phi\in K^\perp_{\boldsymbol\mu}:\ \|\phi\|\le\Lambda\eta_\theta,\ |\phi|\le\delta\W_{\boldsymbol\mu}\ \quad \text{a.e. in} \quad \R^n\}$$
with
\[
\|\phi_{\boldsymbol\mu}\|\le\Lambda\eta_\theta,\qquad |\phi_{\boldsymbol\mu}|\le\delta \W_{\boldsymbol\mu}\le\tfrac12 \mathcal V_{\boldsymbol\mu},
\]
\begin{equation}\label{Tphistar}
\Big\|\frac{\phi_{\boldsymbol\mu}}{\W_{\boldsymbol\mu}}\Big\|_{L^\infty(\R^n)}\le C\theta^{-\frac{n-2}{4}}\eta_\theta\longrightarrow0\qquad\text{as }\theta\to0,
\end{equation}
and $\boldsymbol t\mapsto\phi_{\boldsymbol\mu}$ is continuous in $\mathcal D$.
\end{proposition}
\begin{proof}

We follow the proof of Proposition \ref{prop:phi}. First of all, we can use Proposition~\ref{prop:Terror} in order to prove the error bounds corresponding to Proposition~\ref{prop:error}, while Lemma~\ref{lem:Tlinear} gives the linear invertibility estimate corresponding to Lemma~\ref{lem:linear}. \ \\
Moreover, Lemma \ref{lem:Npoint} holds with $\W_{\boldsymbol\mu}$ in place of $\W_\mu$ with the same proof, since it uses only $\W_{\boldsymbol\mu}^q\le C\sum_{i}\U_{\lambda_i}^q$, Lemma \ref{lem:key} and $\|\W_{\boldsymbol\mu}\|_{2^*}\le\ell\|\U\|_{2^*}$. \ \\
Hence $\mathcal B_{\boldsymbol\mu}$ is closed in $\mathcal D$ and, choosing $\delta$ and $\Lambda$ as for two bubbles, the fixed point map is a contraction on $\mathcal B_{\boldsymbol\mu}$ in the Dirichlet norm, with constant $C(\delta+\e)\le\frac12$ and it preserves also the condition $\|\phi\|\le\Lambda\eta_\theta$. It remains to control the multipliers and to check the pointwise condition. \ \\ \\
\emph{The multipliers.} Let $\phi\in\mathcal B_{\boldsymbol\mu}$, let $h(\phi)$ be defined as in the proof of Proposition \ref{prop:phi}, with $\mathcal V_{\boldsymbol\mu}$ in place of $\mathcal V_\mu$, and let $\psi$ be its image under the fixed point map. \ \\
Then $\psi\in K^\perp_{\boldsymbol\mu}$, $\|\psi\|\le\Lambda\eta_\theta$ and
\begin{equation}\label{Tpsieq}
-\Delta\psi-f'(\mathcal V_{\boldsymbol\mu})\psi=h(\phi)+\sum_{j=1}^k\mathfrak c_j(-\Delta Y_j)
\end{equation}
for some $\mathfrak c_1,\dots,\mathfrak c_k\in\R$. Now, testing \eqref{Tpsieq} with $Z_{\mu_l}$ and using $\langle\psi,Z_{\mu_l}\rangle=0$, we get the linear system
\[
\sum_{j=1}^k\mathfrak c_j\langle Y_j,Z_{\mu_l}\rangle=-\int_{\R^n}f'(\mathcal V_{\boldsymbol\mu})\psi Z_{\mu_l}\,dx-\int_{\R^n}h(\phi)Z_{\mu_l}\,dx,\qquad l=1,\dots,k .
\]
Furthermore, by \ref{loc:c} of Lemma \ref{lem:loc}, its matrix $(\langle Y_j,Z_{\mu_l}\rangle)_{lj}$ converges to $\|Z\|^2\,\mathrm{Id}$ as $\theta\to0$, uniformly in $\boldsymbol t\in\mathcal T$, and hence it has a uniformly bounded inverse. So, by H\"older's inequality, we get that
\begin{equation}\label{Tmult}
\sum_{j=1}^k|\mathfrak c_j|\le C\big(\|\psi\|+\|h(\phi)\|_s\big)\le C\,(\Lambda+1)\,\eta_\theta .
\end{equation} \ \\
\emph{The pointwise condition.} We observe that, by Proposition \ref{prop:Terror} and Lemma \ref{lem:Npoint}, we have 
$$|h(\phi)|\le C\W_{\boldsymbol\mu}^p \qquad \mbox{and} \qquad |\Delta Y_j|\le C\W_{\boldsymbol\mu}^p.$$
Therefore, by \eqref{Tmult}, the right-hand side of \eqref{Tpsieq} is bounded by $C\W_{\boldsymbol\mu}^p$ for $\theta$ small. Finally, by \eqref{Tpar} and Kelvin symmetry all the ratios between consecutive scales belong to $\left[\frac\theta2,2\theta\right]$, so that $\W_{\boldsymbol\mu}$ is of the form \eqref{gentower}, both in the even and in the odd case. \ \\
Hence Lemma \ref{lem:post} gives
\[
\Big\|\frac{\psi}{\W_{\boldsymbol\mu}}\Big\|_{L^\infty(\R^n)}\le C\big(\theta^{-\frac{n-2}{4}}\|\psi\|+\theta\big)\le C\,(\Lambda+1)\,\theta^{-\frac{n-2}{4}}\eta_\theta ,
\]
where we used $\theta\le C\theta^{-\frac{n-2}{4}}\eta_\theta$, as in \eqref{psistar} with $\mu=\theta^{\frac12}$. The right-hand side tends to $0$ as $\theta\to0$, so $|\psi|\le\delta\W_{\boldsymbol\mu}$ for $\theta$ small and the contraction mapping principle gives $\phi_{\boldsymbol\mu}$. So, taking $\psi=\phi_{\boldsymbol\mu}$, we get \eqref{Tphistar}. \ \\ \\
\emph{Continuity.}
For fixed $\theta$ and $\e$, continuity in $\boldsymbol t$ follows as in Step 6 of the proof of Proposition~\ref{prop:phi}. Indeed, the scales stay in a compact subset of $(0,\infty)$, the $k$ multipliers are bounded, and uniqueness in $\mathcal B_{\boldsymbol\mu}$ identifies every subsequential limit.
\end{proof}

\subsection{The reduced system}
Let us note that, by Proposition \ref{prop:Tphi}, $u=\mathcal V_{\boldsymbol\mu}+\phi_{\boldsymbol\mu}$ solves \eqref{pb3} if and only if
\[
F_j(\boldsymbol t):=\int_{\R^n}S_\e(\mathcal V_{\boldsymbol\mu}+\phi_{\boldsymbol\mu})Z_{\mu_j}\,dx=0,\qquad j=1,\dots,k,
\]
because the matrix $(\langle Y_j,Y_l\rangle)_{jl}$ is close to $2\|Z\|^2\,\mathrm{Id}$. The building block of the reduced system is the interaction of two consecutive bubbles.

\begin{lemma}\label{lem:Tpair}
Let $0<\lambda<\nu$ and $\varsigma:=\frac{\lambda}{\nu}\to0$. Then
\[\int_{\R^n}\big[(\U_\lambda+\U_{\nu})^p-\U_\lambda^p-\U_{\nu}^p\big]Z_\lambda=A_n\varsigma^{\frac{n-2}{2}}+o\big(\varsigma^{\frac{n-2}{2}}\big)
\]
and
\[
\int_{\R^n}\mathcal N(\U_\lambda+\U_{\nu})Z_\lambda=B_{n,\a}\varsigma^{\frac{n-\a}{2}}+o\big(\varsigma^{\frac{n-\a}{2}}\big)
\]
and the same holds, with the opposite sign, if $Z_\lambda$ is replaced by $Z_{\nu}$.
\end{lemma}
\begin{proof}
We know that, both integrals are invariant under the dilation $\mathfrak D_R$ with $R=\sqrt{\lambda\nu}$, since 
$$\mathcal N(\mathfrak D_Ru)=R^{-\frac{n+2}{2}}\mathcal N(u)\left(\frac{\cdot}{R}\right)$$
and the two integrals are $P_{\rm loc}(\varsigma^{1/2})$ and $P_{\rm nl}(\varsigma^{1/2})$. Finally, the claim follows from \eqref{Ploc}, \eqref{Pnl} and, for $Z_{\nu}$, from $\mathcal KZ_{\varrho^{-1}}=-Z_\varrho$ with $\varrho=\varsigma^{1/2}$.
\end{proof}
\noindent Let us point out also that, in the tower, $\U_{\mu_j}$ is the bubble with smaller scale of the pair $(\U_{\mu_j},\U_{\mu_{j+1}})$, with ratio $\rho_j$, and the bubble with larger scale of the pair $(\U_{\mu_{j-1}},\U_{\mu_j})$, with ratio $\rho_{j-1}$, while the non-consecutive interactions are of higher order. \ \\
Therefore, it is then natural to set
\[
\Phi_\e(\rho):=c_\e^pA_n\rho^{\frac{n-2}{2}}-\e c_\e^{2q-1}B_{n,\a}\rho^{\frac{n-\a}{2}} .
\]

\noindent\emph{The cancellations in the tower.} The main terms of the reduced system are of order $\theta^{\frac{n-2}{2}}$ and, as in Subsection \ref{sub:rem}, all the terms of order $\e$ must disappear. Now this must hold for each one of the $\ell$ bubbles, and we use the following facts.
\begin{enumerate}[label=(\roman*)]
\item By the choice of $c_\e$, every bubble of the tower (also the central one in the odd case) is an exact solution after multiplication by $c_\e$. So $S_\e(\mathcal V_{\boldsymbol\mu})=c_\e^pR_p-\e c_\e^{2q-1}R_{\mathcal N}$ contains only interaction terms.
\item The self-interaction of the $j$-th bubble has zero projection, since $\int_{\R^n}\U_{\mu_j}^pZ_{\mu_j}=0$.
\item Each $Y_j$ is the derivative of $\W_{\boldsymbol\mu}$ with respect to one parameter. So the linear part of the remainder is controlled by $D_jS_\e(\mathcal V_{\boldsymbol\mu})$, which is of order $\eta_\theta$ by Proposition \ref{prop:Terror}. This is the content of Proposition \ref{prop:Trem} below.
\item The interaction between $\U_{\mu_j}$ and $\U_{\mu_{j+1}}$ appears in $F_j$ and in $F_{j+1}$ with opposite signs, by Lemma \ref{lem:Tpair}. Therefore, in the sum $F_1+\dots+F_j$ all the interactions cancel, except for the last one (see \eqref{telescopic}).
\end{enumerate}

\begin{proposition}\label{prop:Trem}
Let us assume \eqref{Tpar} and, for $j=1,\dots,k$, let
\[
\Theta_j:=\int_{\R^n}\big[S_\e(\mathcal V_{\boldsymbol\mu}+\phi_{\boldsymbol\mu})-S_\e(\mathcal V_{\boldsymbol\mu})\big]Z_{\mu_j}\,dx .
\]
Then, uniformly in $\boldsymbol t\in\mathcal T$,
\[
|\Theta_j|\le C\eta_\theta^2=o\big(\theta^{\frac{n-2}{2}}\big).
\]
\end{proposition}
\begin{proof}
We write $\W=\W_{\boldsymbol\mu}$, $\mathcal V=\mathcal V_{\boldsymbol\mu}$, $\phi=\phi_{\boldsymbol\mu}$ and we define $S_\e'(\mathcal V)$ as in \eqref{Sprime}. Now, as for the case of the two bubbles, we have
\[
S_\e(\mathcal V+\phi)-S_\e(\mathcal V)=S_\e'(\mathcal V)[\phi]+Q(\phi)-\e\big[\mathcal N(\mathcal V+\phi)-\mathcal N(\mathcal V)-\mathcal N'(\mathcal V)[\phi]\big].
\]
\emph{Linear part.} Let us consider $D_j=\mu_j\partial_{\mu_j}$, where $\e$ and the remaining scales $\mu_i$, for $i\neq j$, are fixed. We note that, only $\U_{\mu_j}$ and $\U_{\mu_j^{-1}}$ depend on $\mu_j$, so that $D_j\mathcal V=c_\e Y_j$ and
\[
D_j\sum_{i=1}^\ell\U_{\lambda_i}^p=p\big(\U_{\mu_j}^{p-1}Z_{\mu_j}-\U_{\mu_j^{-1}}^{p-1}Z_{\mu_j^{-1}}\big)=-\Delta Y_j .
\]
Hence, as in the proof of Lemma \ref{lem:cancel}, we have 
\[
S_\e'(\mathcal V)[Y_j]=\big(c_\e^{p-1}-1-\e\kappa_{n,\a}c_\e^{2q-2}\big)(-\Delta Y_j)+c_\e^{p-1}D_jR_p-\e c_\e^{2q-2}D_jR_{\mathcal N}=c_\e^{-1}D_jS_\e(\mathcal V),
\]
since the first coefficient vanishes by \eqref{eqc}.  \ \\
We stress that this holds for every $j$ separately, even if the bubble $\U_{\mu_j}$ interacts with all the other ones: the interactions are contained in $D_jR_p$ and $D_jR_{\mathcal N}$. Moreover $S_\e'(\mathcal V)$ is symmetric and $\mathcal K^\sharp\big(S_\e'(\mathcal V)[\phi]\big)=S_\e'(\mathcal V)[\phi]$. Furthermore, since $\mathcal KZ_{\mu_j}=-Z_{\mu_j^{-1}}$, we obtain that
\[
\int_{\R^n}S_\e'(\mathcal V)[\phi]\,Z_{\mu_j}\,dx=\frac12\int_{\R^n}S_\e'(\mathcal V)[\phi]\,Y_j\,dx=\frac1{2c_\e}\int_{\R^n}\phi\,D_jS_\e(\mathcal V)\,dx .
\]
By Proposition \ref{prop:Terror} and Proposition \ref{prop:Tphi}, the right-hand side is at most $C\|\phi\|\,\|D_jS_\e(\mathcal V)\|_s\le C\eta_\theta^2$. \ \\ \\
\emph{Quadratic part.} By Proposition \ref{prop:Tphi} we have $\frac12\mathcal V\le\mathcal V+t\phi\le\frac32\mathcal V$ for $0\le t\le1$, and $|Z_{\mu_j}|\le C\U_{\mu_j}\le C\W$. Moreover 
$$I_\a*\W^q\le C\sum_{i}\U_{\lambda_i}^{r_\a}\le C\W^{r_\a}.$$
Hence, as in the proof of Proposition \ref{prop:rem}, the quadratic part tested against $Z_{\mu_j}$ is at most
\[
C\int_{\R^n}\W^{p-1}\phi^2\,dx+C\e\,\|\W^{q-1}\phi\|_{s_\a}^2\le C\|\phi\|^2\le C\eta_\theta^2 .
\]
Finally, $\eta_\theta^2=\eta^{2}\left(\theta^{\frac12}\right)=o\big(\theta^{\frac{n-2}{2}}\big)$ by \eqref{eta}. All the constants are uniform in $\boldsymbol t\in\mathcal T$ and the claim follows.
\end{proof}

\begin{proposition}\label{prop:Tsystem}
Under the assumption \eqref{Tpar}, uniformly in $\boldsymbol t\in\mathcal T$, we get that
\[
F_j=\Phi_\e(\rho_j)-\Phi_\e(\rho_{j-1})+o\big(\theta^{\frac{n-2}{2}}\big),\qquad j=1,\dots,k .
\]
In particular, since $\Phi_\e(\rho_0)=0$,
\begin{equation}\label{telescopic}
\sum_{i=1}^jF_i=\Phi_\e(\rho_j)+o\big(\theta^{\frac{n-2}{2}}\big),\qquad j=1,\dots,k .
\end{equation}
\end{proposition}
\begin{proof}
As in \eqref{Fsplit}, we obtain
\[
F_j={}c_\e^p\int_{\R^n}R_pZ_{\mu_j}\,dx-\e c_\e^{2q-1}\int_{\R^n}\mathcal N(\W_{\boldsymbol\mu})Z_{\mu_j}\,dx +\Theta_j+\mathcal O\bigl(\e\theta^{\frac{n-2}{2}}\bigr),
\]
where $\Theta_j$ is defined in Proposition \ref{prop:Trem}. \ \\
Indeed, the term at scale $\mu_j$ vanishes since
$\int_{\R^n}\U_{\mu_j}^p Z_{\mu_j}\,dx=0$, while denoting with $\lambda_1<\cdots<\lambda_\ell$ the scales of the tower so that $\lambda_j=\mu_j$ for $1\le j\le k$, \ref{loc:c} of Lemma~\ref{lem:loc} gives
\[
  \e c_\e^{2q-1}\kappa_{n,\alpha}
  \sum_{\substack{1\le i\le\ell\\ i\ne j}}
  \left|\int_{\R^n} \U_{\lambda_i}^{p}\,Z_{\mu_j}\,dx\right|
  = \mathcal O\bigl(\e\theta^{\frac{n-2}{2}}\bigr).
\]
\emph{Local part.} Write $W=\W_{\boldsymbol\mu}$ and $N_i=\U_{i-1}+\U_{i+1}$, with the convention of Lemma~\ref{lem:loc}. On $A_j$, Taylor's formula with $W=\U_j+(W-\U_j)$ gives
\[
 R_pZ_{\mu_j}=p\U_j^{p-1}N_j Z_{\mu_j}+\mathcal O(G_j),\qquad
 G_j=\U_j^{p-1}N_j^2+\U_jN_j^p+\theta^{(n-2)/2}\U_j^pN_j .
\]
The two estimates in \eqref{r:basic}, rescaled for each neighbour, and Lemma~\ref{lem:loc}\ref{loc:c} give $\int_{A_j}G_j=o(\theta^{\frac{n-2}{2}})$. On $A_i$, $i\ne j$, we have $|R_pZ_{\mu_j}|\le C\U_i^{p-1}N_i\U_j$. Using $2N_i\U_j\le N_i^2+\U_j^2$ and the second estimate in \eqref{r:basic} for each pair on the side where $\U_i$ dominates gives the same order. \ \\
The two leading integrals on $A_j$ may be extended to $\R^n$ with an error $o(\theta^{\frac{n-2}{2}})$. Indeed, after rescaling at $\mu_j$ and dividing by the corresponding scale ratio raised to the power $\frac{n-2}{2}$, the integrands are bounded by $C\U^p(y)$ for the outer neighbour and $C\U^p(y)|y|^{2-n}$ for the inner one. Both bounds are integrable, and $\mathbf{1}_{A_j/\mu_j}\to1$ almost everywhere. At $j=1$ the inner term is omitted. \ \\
Moreover, by the pair principle and Lemma \ref{lem:Tpair}, the two main terms give $A_n\rho_j^{\frac{n-2}{2}}$ and $-A_n\rho_{j-1}^{\frac{n-2}{2}}$, up to $o(\theta^{\frac{n-2}{2}})$.
\ \\ \\
\emph{Nonlocal part.}
By Kelvin symmetry, as in \eqref{PnlH}, we have that
\[
  \int_{\R^n}\mathcal N(\W_{\boldsymbol\mu})\,Z_{\mu_j}\,dx
  =\frac{1}{4q}\,\mu_j\partial_{\mu_j}H(\W_{\boldsymbol\mu}).
\]
Now, writing $\lambda_1<\cdots<\lambda_\ell$ for the scales of the tower, we expand the Hartree energy as
\[
  H(\W_{\boldsymbol\mu})
  =\ell H(\U)
   +2\sum_{1\le i<m\le\ell}
      \bar h\left(\frac{\lambda_i}{\lambda_m}\right)
   +\mathfrak R,
  \qquad
  \bar h(s):=\int_{\R^n}(I_\alpha*\U_s^q)\,\U^q\,dx .
\]
The computation following \eqref{hI2} gives
\[
  s\bar h'(s)
  =\frac{n-\alpha}{2}\,h_{n,\alpha}\,
    s^{\frac{n-\alpha}{2}}(1+o(1))
  \qquad\text{as }s\to0.
\]
Moreover, among the consecutive ratios, only $\rho_{j-1}$ and $\rho_j$ depend on $\mu_j$, with the inner ratio absent when $j=1$.
Each occurs twice by Kelvin symmetry, except for the middle ratio
$\rho_k=\mu_k^2$ in an even tower. This ratio occurs once and
satisfies $\mu_k\partial_{\mu_k}\rho_k=2\rho_k$. Thus, in both
the even and the odd case,
\[
  \mu_j\partial_{\mu_j}
  \left(2\sum_{i=1}^{\ell-1}
    \bar h\left(\frac{\lambda_i}{\lambda_{i+1}}\right)\right)
  =4\bigl[\rho_j\bar h'(\rho_j)
          -\rho_{j-1}\bar h'(\rho_{j-1})\bigr],
\]
where the second term is omitted for $j=1$. \ \\
Furthermore, for a nonconsecutive pair, $s=\frac{\lambda_i}{\lambda_m}\le4\theta^2$
and $|\mu_j\partial_{\mu_j}s|\le2s$. Hence the total contribution
of these pairs to the derivative is $\mathcal O(\theta^{n-\alpha})$.
Write $P=\sum_i\U_i^q$, $R_q=W^q-P$ with $W=\W_{\boldsymbol\mu}$, and $\mathcal B(f,g)=\int_{\R^n}(I_\a*f)g$. Then $\mathfrak R=2\mathcal B(P,R_q)+\mathcal B(R_q,R_q)$. On $A_i$, Proposition~\ref{prop:Terror} and its proof give $|R_q|+|D_jR_q|\le C\U_i^{q-1}N_i$, while
\[
 I_\a*P+|D_j(I_\a*P)|\le C\sum_m\U_m^{r_\a}\le C\U_i^{r_\a}.
\]
Since $r_\a+q-1=p$, the mixed term and its derivative are bounded by $C\sum_i\int_{A_i}\U_i^pN_i=O(\theta^{\frac{n-2}{2}})$. For the quadratic term, the Hardy--Littlewood--Sobolev inequality bounds its absolute value and that of its derivative by $C(\|R_q\|_{s_\a}+\|D_jR_q\|_{s_\a})^2$. The adjacent-pair estimates of Section~\ref{sec:error}, with $\mu\asymp\theta^{\frac 12}$, bound the last two norms by $C(\theta^{\frac{n-2}{2}}|\log\theta|+\theta^{\frac{n+\a}{4}})$. Hence
\[
  |\mathfrak R|+|D_j\mathfrak R|=o\bigl(\theta^{(n-\alpha)/2}\bigr).
\]
Dividing by $4q$ and using \eqref{Bdef}, we conclude that, with
$\rho_0=0$,
\[
  \int_{\R^n}\mathcal N(\W_{\boldsymbol\mu})\,Z_{\mu_j}\,dx
  =B_{n,\alpha}
   \left(\rho_j^{\frac{n-\alpha}{2}}
        -\rho_{j-1}^{\frac{n-\alpha}{2}}\right)
   +o\bigl(\theta^{\frac{n-\alpha}{2}}\bigr).
\]
\emph{The remainder.}
By Proposition \ref{prop:Trem}, $|\Theta_j|\le C\eta_\theta^2=o\bigl(\theta^{\frac{n-2}{2}}\bigr)$.
Finally, $\e=\mathcal O(\theta^{\frac{\alpha-2}{2}})$ by \eqref{Tpar},
so
\[
  \e\,o\bigl(\theta^{\frac{n-\alpha}{2}}\bigr)
  +\mathcal O\bigl(\e\theta^{\frac{n-2}{2}}\bigr)
  =o\bigl(\theta^{\frac{n-2}{2}}\bigr).
\]
This completes the proof.
\end{proof}
\noindent 
Thus, at main order, the reduced system is triangular,
\[
\Phi_\e(\rho_1)=0,\qquad \Phi_\e(\rho_2)-\Phi_\e(\rho_1)=0,\qquad\dots,\qquad \Phi_\e(\rho_k)-\Phi_\e(\rho_{k-1})=0,
\]
that is $\Phi_\e(\rho_j)=0$ for every $j$: all the consecutive ratios are equal to the positive zero of $\Phi_\e$.

\subsection{Proof of Theorem \ref{thm:main} for more than two bubbles}
\begin{proof}
Let $\theta:=\tau_\e^2$, which by \eqref{thetaeps} is the positive zero of $\Phi_\e$. Then \eqref{Tpar} holds with $C_0=\frac{A_n}{B_{n,\a}}$, since $c_\e\ge1$ and $2q-1-p>0$. \ \\
Furthermore, since 
$$\Phi_\e(\theta t)=c_\e^pA_n\theta^{\frac{n-2}{2}}g(t),$$
with $g(t):=t^{\frac{n-2}{2}}-t^{\frac{n-\a}{2}}$, Proposition \ref{prop:Tsystem} gives
\[
F_j(\boldsymbol t)=c_\e^pA_n\theta^{\frac{n-2}{2}}\big[g(t_j)-g(t_{j-1})+o(1)\big],\qquad g(t_0):=0 .
\]
The map $\boldsymbol t\mapsto(g(t_1),g(t_2)-g(t_1),\dots,g(t_k)-g(t_{k-1}))$ has the unique zero $\boldsymbol 1$ in $\mathcal T$, it does not vanish on $\partial\mathcal T$, and its degree on $(1/2,2)^k$ is $1$: it is a triangular matrix composed with $\boldsymbol g$ with determinant $1$, and the Jacobian of $\boldsymbol g=(g(t_1),\dots,g(t_k))$ at $\boldsymbol 1$ is $g'(1)\,\mathrm{Id}$, with $g'(1)=\frac{\a-2}{2}>0$. \ \\
Therefore, since $\boldsymbol t\mapsto F(\boldsymbol t)$ is continuous by Proposition \ref{prop:Tphi}, a homotopy (for instance between $\big(c_\e^pA_n\theta^{\frac{n-2}{2}}\big)^{-1}\boldsymbol F$ and the map above, with $\boldsymbol F:=(F_1,\dots,F_k)$, which does not vanish on $\partial\mathcal T$ for $\e$ small since the $o(1)$ is uniform in $\boldsymbol t$) gives, for $\e$ small, a zero $\boldsymbol t_\e$ of $\boldsymbol F$. \ \\
At this zero
$$g(t_{j,\e})-g(t_{j-1,\e})=o(1) \qquad \mbox{for every} \qquad j=1, \cdots, k;$$
hence, recursively, $\boldsymbol t_\e\to\boldsymbol 1$, that is $\rho_{j,\e}=\tau_\e^2(1+o(1))$ for every $j$.
Finally, since $\mu_j=\mu_{j+1}\rho_j$, with $\mu_{k+1}=\mu_k^{-1}$ in the even case and $\mu_{k+1}=1$ in the odd case, we get
\[
\mu_{j,\e}=\tau_\e^{2(k-j)+1}\big(1+o(1)\big)\ \ (\text{even case}),\qquad \mu_{j,\e}=\tau_\e^{2(k-j+1)}\big(1+o(1)\big)\ \ (\text{odd case}).
\]
So $u_\e:=\mathcal V_{\boldsymbol\mu_\e}+\phi_{\boldsymbol\mu_\e}$ solves \eqref{pb3}, and $\|\phi_{\boldsymbol\mu_\e}\|\le C\eta(\tau_\e)$ and $u_\e\ge\frac12\mathcal V_{\boldsymbol\mu_\e}>0$ by Proposition \ref{prop:Tphi}. Finally, since $\theta^{\frac12}=\tau_\e$, \eqref{Tphistar} gives \eqref{relerr}.
\end{proof}

\begin{remark}
For $k=1$ in the even case we find $\mu_\e=\tau_\e(1+o(1))$, the two-bubble result. In general, all the consecutive ratios are equal to $\tau_\e^2$ at main order, which is the ratio $\mu_\e/\mu_\e^{-1}$ of the two-bubble solution: each pair of consecutive bubbles of the tower is, up to a dilation, the two-bubble configuration.
\end{remark}
\endgroup

\appendix 
\section{Some useful lemmas}
\setcounter{equation}{0}
\noindent We will use the following elementary inequalities.
\begin{lemma}\label{Lemma}
Let $a\ge b\ge0$ with $a>0$, and let $t>0$. Then
\begin{equation}\label{elem1}
0\le(a+b)^t-a^t\le C_t\,a^{t-1}b .
\end{equation}
If $t>1$, then also
\begin{equation}\label{elem2}
0\le(a+b)^t-a^t-b^t\le C_t\,a^{t-1}b,\qquad
\big|(a+b)^t-a^t-ta^{t-1}b\big|\le C_t\big(a^{t-2}b^2+b^t\big).
\end{equation}
\end{lemma}
\begin{proof}
By the mean value theorem, $(a+b)^t-a^t=t\xi^{t-1}b$ with $\xi\in[a,2a]$, and $\xi^{t-1}\le\max\{1,2^{t-1}\}a^{t-1}$. This gives \eqref{elem1}. The first inequality in \eqref{elem2} follows because $(a+b)^t\ge a^t+b^t$ for $t>1$. For the second one, Taylor's formula with $\xi\in[a,a+b]$ gives the bound $Ca^{t-2}b^2$ if $t\ge2$. If $1<t<2$, it gives the same bound when $b\le a/2$, while for $a/2<b\le a$ every term is bounded by $Cb^t$.
\end{proof}
\begin{lemma}\label{lem:sumpower}
For every $t>0$ and every $a,b\ge0$,
\[
(a+b)^t\le2^t\,\big(a^t+b^t\big).
\]
\end{lemma}
\begin{proof}
Since $a+b\le2\max\{a,b\}$, we have $(a+b)^t\le2^t\max\{a,b\}^t\le2^t\,(a^t+b^t)$.
\end{proof}

\begin{lemma}\label{lem:compact}
If $\psi_k\rightharpoonup0$ weakly in $\mathcal D$, then
\[
\lim_{k \to\infty}\int_{\R^n}\U^{p-1}\psi_k^2\,dy=0 .
\]
In other words, the embedding $\mathcal D\hookrightarrow L^2(\R^n,\U^{p-1}dy)$ is compact.
\end{lemma}
\begin{proof}
Since $(\psi_k)$ converges weakly, it is bounded in $\mathcal D$, and by Sobolev's inequality $\|\psi_k\|_{L^{2^*}}\le M$ for some $M>0$. Let $\delta>0$. By H\"older's inequality with exponents $\frac n2$ and $\frac n{n-2}$, and since $(p-1)\frac n2=2^*$,
\[
\int_{|y|>R}\U^{p-1}\psi_k^2\,dy\le\Big(\int_{|y|>R}\U^{2^*}dy\Big)^{\frac2n}\|\psi_k\|_{L^{2^*}}^2\le M^2\Big(\int_{|y|>R}\U^{2^*}dy\Big)^{\frac2n}.
\]
Since $\U\in L^{2^*}(\R^n)$, we can choose $R>0$ such that the right-hand side is at most $\delta$ for every $k$. On $B_R$ we have $\U^{p-1}\le\gamma_n^{p-1}$. Moreover $(\psi_k)$ is bounded in $H^1(B_R)$ and converges weakly to $0$ there, so $\psi_k\to0$ in $L^2(B_R)$ by Rellich's theorem. Therefore
\[
\limsup_{k \to\infty}\int_{\R^n}\U^{p-1}\psi_k^2\,dy\le\gamma_n^{p-1}\lim_{k \to\infty}\|\psi_k\|_{L^2(B_R)}^2+\delta=\delta .
\]
Since $\delta>0$ is arbitrary, the claim follows.
\end{proof}

\section*{Data Availability Statements}
All data generated or analysed during this study are included in this article.
\section*{Declarations}
\textbf{Conflicts of Interest:} The authors declare they have no financial interests.
\section*{Acknowledgements}
\noindent G. M. Rago acknowledges support from the INdAM-GNAMPA project “Singolarit\`a, nonlinearit\`a e interazioni non locali: nuovi approcci analitici per equazioni differenziali e sistemi” (CUP E53C25002010001).\ \\
The authors acknowledge the use of ChatGPT (OpenAI) and Claude (Anthropic) to assist selected calculations and
the drafting and revision of the manuscript. They have independently verified all mathematical
arguments and calculations and take full responsibility for the content of the paper.

\end{document}